\documentclass[11pt]{amsart}
\usepackage[margin=1in]{geometry}
\usepackage[T1]{fontenc}
\usepackage{amsmath,amssymb,amsthm,mathtools}
\usepackage{lmodern}
\usepackage{microtype}
\usepackage{booktabs}
\usepackage{enumitem}
\usepackage[colorlinks=true,allcolors=blue]{hyperref}
\usepackage[msc-links, lite, alphabetic]{amsrefs}
\usepackage{mathrsfs}
\usepackage{comment}

\newcommand{\defeq}{\mathrel{\mathop:}=}

\newtheorem{theorem}{Theorem}[section]
\newtheorem{lemma}[theorem]{Lemma}
\newtheorem{proposition}[theorem]{Proposition}
\newtheorem{corollary}[theorem]{Corollary}
\newtheorem{conjecture}[theorem]{Conjecture}
\newtheorem{question}[theorem]{Question}
\theoremstyle{definition}

\theoremstyle{remark}
\newtheorem{remark}[theorem]{Remark}
\numberwithin{equation}{section}

\DeclareMathOperator{\Ric}{Ric}
\DeclareMathOperator{\Sc}{Sc}

\DeclareMathOperator{\Vol}{Vol}
\DeclareMathOperator{\diam}{diam}

\DeclareMathOperator{\UW}{UW}

\DeclareMathOperator{\Hess}{Hess}
\newcommand{\dist}{\mathsf{d}}
\newcommand{\R}{\mathbb R}
\newcommand{\Z}{\mathbb Z}
\newcommand{\eps}{\varepsilon}

\hypersetup{
 pdftitle={Urysohn width and volume growth of manifolds with nonnegative Ricci curvature},
 pdfsubject={Urysohn width and volume growth of manifolds with nonnegative Ricci curvature},
 bookmarksnumbered=true
}

\title{Urysohn width and volume growth of manifolds with nonnegative Ricci curvature}
\author{Xingyu Zhu}
\date{}
\address{Department of Mathematics\\ Michigan State University\\ Lansing 48824}
\email{\href{mailto:zhuxing3@msu.edu}{zhuxing3@msu.edu}}

\begin{document}

\begin{abstract}
In view of recent affirmative answers to Gromov's Urysohn codimension-two width bound conjecture and the codimension-two volume growth conjecture, we study how the Urysohn widths and volume growth are related on manifolds with nonnegative Ricci curvature. We show that neither quantity controls the other in general. 

More precisely, we construct closed manifolds with positive Ricci curvature for which the ratio of the volume to the product of the widths is arbitrarily large in every dimension $n\ge4$ or arbitrarily small in every dimension $n\ge3$. Then we construct for all $k\ge10$ and $n\ge k+2$, a complete $n$-manifold with nonnegative Ricci curvature, finite $k$-width and polynomial volume growth order faster than $k$. The highlight in these constructions is the circle surgery inside the Voronoi cells.

On the other hand, with additional volume noncollapsing condition, we show that finiteness of the $k$-width is equivalent to uniform volume growth of order at most $k$.

In addition, we show that on every closed three-manifold with nonnegative Ricci curvature the product of the widths bounds the volume from above. Combining with the counterexamples, we give a complete answer to the relation between volume and product of widths for closed manifolds with nonnegative Ricci curvature, extending a result of Perelman.
\end{abstract}
\maketitle
\setcounter{tocdepth}{1}

\section{Introduction}\label{sec:intro}
The purpose of this paper is to study the relation between Urysohn width and polynomial volume growth order for manifolds with nonnegative Ricci curvature. This topic links together two conjectures of Gromov, concerning different metric quantities characterizing positive scalar curvature in large scales. 
\subsection{Background: Two conjectures of Gromov}
Let $X$ be a metric space and let $k\ge0$ be an integer. The \emph{Urysohn $k$-width} $\UW_k(X)$ is the infimum of all $\delta>0$ for which there is a continuous map from $X$ to a polyhedron of dimension at most $k$ all of whose fibers have diameter at most $\delta$. A small value of $\UW_k(X)$ means that $X$ is at most $k$-dimensional when it is viewed at scales larger than $\UW_k(X)$. For a connected Riemannian
$n$-manifold $M$,
\[
 \diam M=\UW_0(M)\ge\UW_1(M)\ge\cdots\ge\UW_{n-1}(M)\ge\UW_n(M)=0 .
\]

Gromov \cite{Gromov86} proposed that uniformly positive scalar curvature forces a complete $n$-manifold to be at most $(n-2)$-dimensional at large scales. This principle is formulated in two ways.

\begin{conjecture}[\cite{Gromov86}*{2.A.(c)} ]\label{conj:width}
For every $n$ there is a constant $C_n$ such that every complete Riemannian $n$-manifold $(M,g)$ with $\Sc_g\ge1$ satisfies
\[
 \UW_{n-2}(M)\le C_n .
\]
\end{conjecture}
With nonnegative Ricci curvature, Bishop(-Gromov) inequality implies that the volume of a ball of radius $R$ has polynomial growth in $R$ of order at most the dimension of the manifold, hence the volume growth order becomes a natural measurement of dimension at large scales.
\begin{conjecture}[\cite{Gromov86}*{2.A.(b)}]
\label{conj:volume}
For every $n$ there is a constant $C_n$ such that every complete Riemannian $n$-manifold $(M,g)$ with $\Ric_g\ge0$ and $\Sc_g\ge1$ satisfies
\[
 \Vol B(p,R)\le C_nR^{n-2}\quad\text{for all }p\in M.
\]
\end{conjecture}
 See also \cites{Gromov96,Gromov23}. Conjecture~\ref{conj:width} is known in dimension three \cites{GromovLawson,Katz}, and a proof in all dimensions has recently been announced by OpenAI \cite{OpenAI}. Conjecture~\ref{conj:volume} in dimension three was proved by Munteanu--Wang \cite{MunteanuWang}, and Chodosh--Li--Stryker \cite{ChodoshLiStryker} with a different method. Their constants are not necessarily universal. Later Wang \cite{WangYipeng} gave a universal constant. Partial results in higher dimensions were obtained in \cite{WangXieZhuZhu}, and proofs in all dimensions have recently been obtained independently by Kong and the author \cite{KongZhu}, Antonelli \cite{Antonelli}, and Ge
\cite{Ge}.

The two conjectures express the same principle with two different measures of large scale ``dimension'', namely, the Urysohn width and the volume growth order. It is natural to ask how the two are related for manifolds with nonnegative Ricci curvature, and the author was asked this question on several occasions. To state it, we use the uniform volume growth function
\[
 V_M(R)=\sup_{x\in M}\Vol B(x,R).
\]

\begin{question}\label{q:main}
Let $(M^n,g)$ be a complete Riemannian manifold with $\Ric_g\ge0$ and let $1\le k\le n-1$.
\begin{enumerate}[label=\textup{(\alph*)}]
\item Does $\UW_k(M)<\infty$ imply that there is a constant $C$ with $V_M(R)\le CR^k$ for all $R\ge1$?
\item If there is a constant $C$ with $V_M(R)\le CR^k$ for all $R\ge1$, is $\UW_k(M)<\infty$?
\end{enumerate}
\end{question}

For $k=n-2$, a positive answer to (a) would yield the expected volume growth order of Conjecture~\ref{conj:volume} from the width bound of Conjecture~\ref{conj:width}. For other values of $k$, Question \ref{q:main} compares the two notions, bounded $k$-width and volume growth of order at most $k$, that are expected or known for the intermediate curvature conditions, see \cite{Antonelli}. %The supremum over all centers is the natural quantity here. For example the paraboloid $\{x_4=x_1^2+x_2^2+x_3^2\}\subset\R^4$ has positive sectional curvature and $\Vol B(p,R)\le C_p R^2$ for each $p$, but $\UW_2=\infty$ and $V_M(R)$ is of order $R^3$.

For closed manifolds all the quantities in Question~\ref{q:main} are finite. We reinterpret this question following Perelman \cite{Perelman} and Gromov \cite{Gromov88}. Put
\[
 P(M)=\prod_{j=0}^{n-1}\UW_j(M).
\]
The closed counterparts of (a) and (b) in Question~\ref{q:main} are the two inequalities
\begin{equation}\label{eq:UL}
 \textup{(U)}\quad \Vol(M)\le C_nP(M),
 \quad
 \textup{(L)}\quad P(M)\le C_n\Vol(M).
\end{equation}
In (U) small widths force small volume, and in (L) small volume forces small widths.

For nonnegative sectional curvature both inequalities hold, by the following theorem of Perelman, which confirms a conjecture of Gromov \cite{Gromov88}.
\begin{theorem}[\cite{Perelman}]\label{thm:perelman}
For every $n$ there are universal constants $0<c_n\le C_n$ such that every closed Riemannian $n$-manifold $M$ with nonnegative sectional curvature satisfies
\[
 c_n\prod_{j=0}^{n-1}\UW_j(M)\le\Vol(M)\le C_n\prod_{j=0}^{n-1}\UW_j(M).
\]
\end{theorem}

\begin{remark}\label{rem:perelman-local}
Although Theorem~\ref{thm:perelman} is stated for closed manifolds, Perelman's argument is local enough to be applied to metric balls in a complete manifold with nonnegative sectional curvature. This is enough to give affirmative answers to both parts of Question~\ref{q:main} when the sectional curvature is nonnegative.
\end{remark}

Theorem~\ref{thm:perelman} and Remark~\ref{rem:perelman-local} settle Question \ref{q:main} when $n=1,2$. It is then natural to determine how much of this relation between width and volume remains true when the sectional curvature is replaced by the Ricci curvature. We will be only interested in the case $n\ge3$, which we assume throughout the paper unless otherwise stated. The equivalence between product of widths and volume used local fibration structure and packing estimates for sectional curvature lower bound in an essential way, so we do not expect the equivalence to entirely carry over to nonnegative Ricci curvature. Then constructing examples that witness the failure becomes another interesting goal. A remote analog is the study of Betti number bounds. Gromov showed sectional curvature lower bounds can bound all Betti numbers, but only the first Betti number bound was expected to survive under Ricci curvature lower bounds. Constructing examples of manifolds with nonnegative Ricci curvature with no higher Betti number bounds was once a central topic, see Sha--Yang \cite{ShaYang}, Menguy~\cite{Menguy2000}, Perelman \cite{Perelman97}. Many gluing techniques developed in those works will also be used here.

We informally state our main results as follows. We show that
\begin{enumerate}
  \item in general neither quantity controls the other 
 in Section~\ref{sec:intro-examples};
 
 \item the widths still bound the volume in dimension three and, in all dimensions, widths $\UW_1$ and $\UW_{n-1}$ still bound corresponding volume growth order in Section~\ref{sec:intro-positive};
 
\item both implications hold for noncollapsed manifolds in Section~\ref{sec:intro-nc}.
\end{enumerate}

Then we elaborate our results with more technical details.

\subsection{First main result: No implication holds in general}
\label{sec:intro-examples}

Our first set of main results are new examples showing that under nonnegative Ricci curvature neither the widths control the volume nor the volume controls the widths. The main novelty is the surgery along with the Voronoi cell construction. We begin with closed manifolds and the inequalities (U) and (L) of \eqref{eq:UL}.

\begin{theorem}\label{thm:closed-examples}
There are following examples.
\begin{enumerate}[label=\textup{(\roman*)}]
\item For every $n\ge3$ there are $\eps_0>0$ and smooth Riemannian metrics $g_\eps$, where $0<\eps<\eps_0$, on $\mathbb{S}^n$ with
\[
 1\le\diam(\mathbb{S}^n,g_\eps)\le2,\quad \Ric_{g_\eps}\ge\tfrac1{512}\,g_\eps,\quad \frac{P(\mathbb{S}^n,g_\eps)}{\Vol(\mathbb{S}^n,g_\eps)}\longrightarrow\infty, \quad\eps\to0.
\]
\item For every $n\ge4$ there are closed Riemannian $n$-manifolds
$(X_R,g_R)$, $R\to\infty$, with $\Ric_{g_R}>0$ and
\[
 \frac{\Vol(X_R,g_R)}{P(X_R,g_R)}\longrightarrow\infty .
\]
For $n=4$ they satisfy $\diam X_R\le CR$, $\UW_2(X_R)\le C$, $\UW_3(X_R)\le CR^{-2}$ and $cR\le\Vol X_R\le CR$.
\end{enumerate}
\end{theorem}

Combined with Theorem~\ref{thm:dim3} below, this determines completely in which dimensions the inequalities \eqref{eq:UL} hold for closed manifolds with $\Ric\ge0$. We summary this result in a chart. It extends the work of Perelman \cite{Perelman}.
\begin{center}
\begin{tabular}{lcc}
\toprule
Dimension & (U)\ \ $\Vol(M)\le C_nP(M)$ & (L)\ \ $P(M)\le C_n\Vol(M)$\\
\midrule
$n=1,2$ & true & true\\
$n=3$ & true & false\\
$n\ge4$ & false & false\\
\bottomrule
\end{tabular}
\end{center}

For noncompact manifolds, the next theorem shows that the answer to Question~\ref{q:main}(a) is negative in general.

\begin{theorem} \label{thm:noncompact-example}
For all integers $k\ge10$ and $n\ge k+2$ there are a complete Riemannian $n$-manifold $(M,g)$ with $\Ric_g\ge0$ and a point $o\in M$ such that $\UW_k(M)<\infty$, but
\[
 cR^{k+\delta_k}\le\Vol B(o,R)\le CR^{k+\delta_k}\quad(R\ge1),
\]
where
\[
 \delta_k=\frac{k^2-12k+24}{k^2-6k+12}\in(0,1).
\]
\end{theorem}

Here $\delta_k$ increases to $1$ as $k\to\infty$. These manifolds are collapsed at infinity. The examples show that, at least for $n\ge12$, the volume bound of Conjecture~\ref{conj:volume} cannot be directly deduced from the width bound of Conjecture~\ref{conj:width}.

The answer to Question~\ref{q:main}(b) is also negative in general. This is shown by an example of Sormani \cite{Sormani98}*{Example~26}, which she constructed to show that the level sets of a Busemann function on a manifold with $\Ric\ge0$ and linear volume growth can have unbounded diameter. It is a complete metric on $\R\times \mathbb S^3$ with $\Ric\ge0$, where the $\mathbb S^3$ carries varying Berger metrics when the $\R$-coordinate changes. More precisely the metric on $\R\times \mathbb S^3$ is
\[
 g=dr^2+u(r)^2\sigma_3^2+w(r)^2(\sigma_1^2+\sigma_2^2),
\]
 where $\sigma_1,\sigma_2,\sigma_3$ are left invariant $1$-forms on $\mathbb{S}^3$ which are orthonormal for the round metric, and $\sigma_3$ is dual to the Hopf field. The function $w$ is increasing with $w\to\infty$ and $w'\to0$, and $uw^2$ is bounded, so that $u\to0$, geometrically the $\mathbb S^1$ fiber collapses, as $r\to\infty$. Since $r$ is the distance to the origin and the level sets of $r$ have volume $2\pi^2uw^2$, we have $V_M(R)\le CR$. The Hopf circles have length $2\pi u$, so $\UW_3(M)<\infty$, and $M$ collapses to $\R^3$ at infinity. Let $h=(h_1,h_2,h_3)$ be the Hopf map from $\mathbb{S}^3$ to the unit sphere in $\R^3$, so that $h^*g_{\mathbb{S}^2}=4(\sigma_1^2+\sigma_2^2)$. Since $w'$ is bounded, the map $(r,\frac12wh_1,\frac12wh_2):M\to\R^3$ is Lipschitz. We can pull an arbitrarily large cube from $\R^3$ back to the manifold. Hence $\UW_2(M)=\infty$ by Corollary~\ref{cor:cube-chart}.

\subsection{Second main result: Volume bounds for $1$-width and codimension-one width} \label{sec:intro-positive}

In spite of aforementioned examples, the widths still bound the volume from above in dimension three.

\begin{theorem}\label{thm:dim3}
There is a universal constant $C$ such that every complete Riemannian three-manifold $(M,g)$ with $\Ric_g\ge0$ has the following properties.
\begin{enumerate}[label=\textup{(\roman*)}]
\item If $M$ is noncompact and $\UW_1(M)<\infty$, then $V_M (R)\le C\,\UW_1(M)\,\UW_2(M)\,R$ for all $R>0$.
\item If $M$ is closed, then $\Vol(M)\le C\,\diam(M)\,\UW_1(M)\,\UW_2(M)$.
\end{enumerate}
\end{theorem}

Note that Part (i) is the codimension-two case of Question~\ref{q:main}(a) in dimension three. Part (ii) is the inequality (U) of \eqref{eq:UL}. Meanwhile, Part (i), and part (ii) when $H^1(M;\R)=0$, the only nontrivial case, are special cases of Theorem \ref{thm:linear} in all dimensions concerning the $1$-width $\UW_1$ and linear volume growth.

\begin{theorem}\label{thm:linear}
For every $n\ge3$ there is a constant $C_n$ such that every complete Riemannian $n$-manifold $(M,g)$ with $\Ric_g\ge0$ has the following properties.
\begin{enumerate}[label=\textup{(\roman*)}]
\item If $M$ is noncompact and $\UW_1(M)<\infty$, then
\[
 V_M(R)\le  C_n\,\UW_1(M)^{n-2}\,\UW_{n-1}(M)\,R.
\]
\item If $M$ is closed and $H^1(M;\R)=0$, then
\[
 \Vol(M)\le C_n\,\diam(M)\,\UW_1(M)^{n-2}\,\UW_{n-1}(M).
\]
\end{enumerate}
\end{theorem}

The product $\UW_1^{\,n-2}\UW_{n-1}$ has the correct order on the flat $\mathbb{T}^{n-1}\times\R$, see Remark~\ref{rem:flat}. See related work \cites{Ma,CucinottaMondino}

We also record a consequence of \cite{KongZhu}*{Theorem~1.3} valid under nonnegative Ricci curvature, which is a partial converse of the theorem of Guth \cite{Guth}, where the volume bounds the $(n-1)$-width from above.

\begin{proposition}\label{prop:codim1}
For every $n\ge2$ there is a constant $C_n$ such that every complete Riemannian $n$-manifold $(M,g)$ with $\Ric_g\ge0$ and $\UW_{n-1}(M)<\infty$ satisfies
\[
 V_M(R)\le C_n\,\UW_{n-1}(M)\,R^{n-1}.
\]
In particular, if $M$ is closed, then $\Vol(M)\le C_n\diam(M)^{n-1}\,\UW_{n-1}(M)$.
\end{proposition}

Proposition~\ref{prop:codim1} and Theorem~\ref{thm:linear} answer Question~\ref{q:main}(a) positively for $k=n-1$ and $k=1$. 

\begin{remark}\label{rem:open}
Without a noncollapsing assumption, there are dimensions for which Question~\ref{q:main} is still open. Part (a) is settled positively for $k=1$ and $k=n-1$ and negatively for $10\le k\le n-2$. We were unable to construct an example for $2\le k\le9$ and $n\ge k+2$. In particular, the codimension-two case $k=n-2$ is open for $4\le n\le11$. For $k=n-1$ the answer to part (b) is positive, and no curvature assumption is needed, see \cites{Guth,LLNR}. For $n\ge4$ and $1\le k\le n-2$ the answer to part (b) is negative. Indeed, if $M$ is Sormani's example, then $N=M\times\R^j\times\mathbb{T}^{n-4-j}$ with $j=\max\{k-2,0\}$ satisfies $V_N(R)\le CR^{j+1}\le CR^k$ for $R\ge1$, and $\UW_{j+2}(N)=\infty$ by Corollary~\ref{cor:cube-chart} applied to the product of the above map with the identity of $\R^j$, hence $\UW_k(N)=\infty$. The remaining case $n=3$, $k=1$ of part (b) is open.
\end{remark}

\subsection{Third main result: Equivalence for Noncollapsed manifolds}\label{sec:intro-nc}

We say that a complete Riemannian manifold $M$ is \emph{ noncollapsed} if $\inf_{x\in M}\Vol B(x,1)>0$. The noncompact examples of Section~\ref{sec:intro-examples} are collapsed at infinity. For noncollapsed manifolds both parts of Question~\ref{q:main} have an affirmative answer. This follows from known ideas in the author's previous works \cites{KongZhu,WangXieZhuZhu}, and we include it for completeness. Part (b) of Question \ref{q:main} is settled by Yu and the author \cite{YuZhu2026}, only requiring the polynomial volume growth condition without any curvature assumptions.

\begin{theorem}[ {\cite{YuZhu2026}*{Theorem~1.3, Definition~2.8}}] \label{thm:yuzhu}
Let $(X,\dist,\mu)$ be a proper metric measure space such that $\inf_{x\in X}\mu(B(x,1/2))>0$ and $\sup_{x\in X}\mu(B(x,R))\le CR^{\alpha}$ for all $R\ge1$ and some constants $C,\alpha>0$. Then $\UW_{\lfloor\alpha\rfloor}(X)<\infty$.
\end{theorem}

The answer to part (a) of Question~\ref{q:main} is given by the following theorem.

\begin{theorem} \label{thm:nc}
Let $n\ge2$, $1\le k\le n-1$ and $v>0$. There is a constant $C(n,k,v)$ with the following property. Let $(M^n,g)$ be a complete Riemannian manifold with $\Ric_g\ge0$. Suppose that for some $W>0$, $\UW_k(M)\le W$ and $\inf_{x\in M}\Vol B(x,W)\ge vW^n$, then
\[
 V_M(R)\le C(n,k,v)\,W^{n-k}R^k.
\]
\end{theorem}

Note that the upper bound $W^{n-k}R^k$ has the form of the inequality (U) for balls. Indeed, the widths $\UW_0,\dots,\UW_{k-1}$ of $B(p,R)$ are at most $2R$, and the widths $\UW_k,\dots,\UW_{n-1}$ are at most $W$. %Theorem~\ref{thm:nc} applies to both closed and noncompact manifolds.

As mentioned, the proof combines the heat-kernel method of Kong and the author \cite{KongZhu} with the argument of Wang--Xie--Zhu and the author \cite{WangXieZhuZhu}, who proved that a noncollapsed limit of $n$-manifolds with $\Ric\ge0$ and $\Sc\ge1$ splits off at most $\R^{n-2}$. By \cite{KongZhu}, the volume bound holds unless some ball of radius comparable to $W$ is close to a ball in a product $\R^{k+1}\times Y$. For noncollapsed manifolds this is excluded as in \cite{WangXieZhuZhu}, with the width hypothesis in the place of the scalar curvature. It will be shown in Lemma~\ref{lem:split-cube} that a noncollapsed manifold that is close to such a product contains a large $(k+1)$-cube with separated opposite faces. The cube is pulled back from the limit, using the local topological stability of regular points \cite{CheegerColdingI}*{Appendix~1}, in the form of Kapovitch--Mondino \cite{KapovitchMondino}*{Theorem 3.3, Remark~3.4}.

\begin{corollary}\label{cor:equiv}
Let $(M^n,g)$ be a complete, uniformly noncollapsed Riemannian manifold with $\Ric_g\ge0$, and let $1\le k\le n-1$. Then $\UW_k(M)<\infty$ if and only if there is a constant $C$ such that $V_M(R)\le CR^k$ for all $R\ge1$.
\end{corollary}

For $k=n-2$ this shows that, for uniformly noncollapsed manifolds with nonnegative Ricci curvature, the conclusions of Conjectures~\ref{conj:width} and~\ref{conj:volume} are equivalent. %Quantitatively, if $\UW_{n-2}(M)\le W$ and every ball of radius $W$ has volume at least $vW^n$, then $\Vol B(p,R)\le C(n,v)W^2R^{n-2}$.

\subsection{Outlines of the constructions}

\subsubsection{Spheres with small volume and large widths.}
The metrics of Theorem~\ref{thm:closed-examples}(i) are doubly warped products $dt^2+a(t)^2d\theta^2+b(t)^2g_{\mathbb{S}^{n-2}}$ on $[0,L]\times\mathbb{S}^1\times\mathbb{S}^{n-2}$, where the sphere factor collapses at $t=0$ and the circle collapses at $t=L$, so that the total space is $\mathbb{S}^n$. Under a Ricci curvature bound the length of the $\mathbb{S}^1$ factor can increase logarithmically toward $t=0$. Indeed, we take $a=\eps f$ and $b=tf/f(0)$ with $f(t)=\left(\log(e^4/\sqrt{t^2+\eps^4})\right)^{1/4}$. We will show the codimension-one width $\UW_{n-1}$ is attained near $t=\eps f(0)$, where the circle has length about $\eps f(0)$, whereas the higher codimension widths $\UW_1,\dots,\UW_{n-2}$ are attained, and most of the volume is located, where $t\sim 1$ and there the circle has length about $\eps$. The different widths in the product are attained at different regions, while the volume does not have this feature, it is just the integration of $ab^{\,n-2}$. This produces the unbounded factor $f(0)\approx(2\log(1/\eps))^{1/4}$ in $P/\Vol$.

\subsubsection{Circle surgery on Voronoi cells in $\mathbb{S}^1\times \mathbb{S}^3$.}
We describe the case $n=4$ in Theorem~\ref{thm:closed-examples}(ii). Let $\mathbb{S}^3(R)$ be the round sphere of radius $R$, $\mathbb{S}^1(\eps)$ a circle of radius $\eps$. In the product $\mathbb{S}^1(\eps)\times \mathbb{S}^3(R)$ the projection onto $\mathbb{S}^3(R)$ has fibers of length $2\pi\eps$, so $\UW_3\le\pi\eps$. At all scales between $\eps$ and $R$ the manifold is roughly $\mathbb{S}^3(R)$, so $\UW_0$, $\UW_1$ and $\UW_2$ are comparable to $R$, and the volume is comparable to the product of the widths $\eps R^3$. We hope to make $\UW_2$ stay uniformly bounded independent of $R$, without changing the volume much in the mean time. We modify the product in a pattern with fixed size. Choose a maximal $1$-separated set $\{p_i\}$ in $\mathbb{S}^3(R)$ and let $\mathcal{C}_i$ be its Voronoi cells, whose definition will be recalled in the proof, so that $B(p_i,1/2)\subset \mathcal{C}_i\subset B(p_i,1)$. For a small fixed $a>0$, remove $\mathbb{S}^1(\eps)\times B(p_i,a)$ from every cell and glue in a copy of $D^2\times \mathbb{S}^2$ along the common boundary $\mathbb{S}^1\times \mathbb{S}^2$. By the construction of Sha--Yang \cite{ShaYang} and M\'aximo--Reiser--Semola \cite{MRS}, the glued piece carries a metric with $\Ric\ge0$. The metric is a product near its boundary, provided that the diameter of $\mathbb{S}^1$ is small compared to the size and the curvature of the ball, namely $\eps\le c\,a^3R^{-2}$. We take $\eps=c_0R^{-2}$ and call the resulting closed manifold $X_R$.

After the surgery, for each cell the $\mathbb{S}^1$ bounds a disk of uniformly bounded size inside the glued piece. As a consequence, $X_R$ admits a continuous map onto the two-dimensional union $\bigcup_i\partial \mathcal{C}_i$ of the cell boundaries in the following way. Outside the glued pieces it is the projection onto $\mathbb{S}^3(R)$ followed by the radial projection of $\mathcal{C}_i\setminus B(p_i,a)$ from $p_i$ onto $\partial \mathcal{C}_i$, and on the glued piece $D^2\times \mathbb{S}^2$ it first projects to $\mathbb{S}^2$ and then sends each $\omega\in \mathbb{S}^2$ to the boundary point of $\mathcal{C}_i$ in the direction $\omega$. Each fiber lies over the union of the radial segments of the cells that end at one boundary point, and has diameter bounded independently of $R$. Hence $\UW_2(X_R)\le C$. The projection to $\mathbb{S}^3(R)$ also extends over the glued pieces, with fibers that are circles of length at most $2\pi\eps$ or points, so $\UW_3(X_R)\le\pi\eps$. At least half of the volume of the product is unchanged. Therefore
\[
 \Vol X_R\asymp\eps R^3\asymp R,
 \quad
 P(X_R)\le CR\cdot CR\cdot C\cdot CR^{-2}\le C .
\]
The same construction carries over to $\mathbb{S}^1\times \mathbb{S}^{n-1}$ for all $n\ge4$. The glued piece $D^2\times \mathbb{S}^{n-2}$ needs a sphere factor of dimension at least two. This is why the examples start in dimension four, in agreement with Theorem~\ref{thm:dim3}, which proves the bound in dimension three. The construction is formulated for a more general base in Proposition~\ref{prop:surgery}.

\subsubsection{The noncompact example.}
Unfortunately, we were unable to find cheap ways to glue the closed 4D examples to construct a noncompact one. Preserving the nonnegative Ricci curvature seems to be a challenge. Instead, we raise the dimension. In reality, Theorem~\ref{thm:noncompact-example} is proved by applying the same surgery to a noncompact base in higher dimensions and then changing the metric conformally. Let $m=k-2\ge8$ be the dimension of the noncompact base manifold.

\emph{Step 1: surgery over a noncompact manifold.} We start from $\mathbb{S}^1(\eps)\times(\R^m,g_B)$, where $g_B$ is the induced metric on the graph of a convex function with bounded gradient. It has nonnegative sectional curvature and is uniformly bilipschitz to the Euclidean metric. Since the Ricci curvature must decay at infinity, we will need increasingly large cells. So we use Voronoi cells whose size at distance $r$ from the origin is comparable to $r^\sigma$ for some $0<\sigma<1$. In each cell we perform the same surgery as in the closed case. Since this surgery is carried out on balls in round spheres, an extra preparation is to first create round balls on the graph. We remove a small cap of the graph and glue in a round sphere which is less curved than the graph, and smooth the edge. This keeps the graph convex and produces a ball of constant curvature, see Lemma~\ref{lem:round}, and the circle surgery is then performed on this ball. Let $3a_i$ and $\kappa_i$ be the radius and the curvature of the round ball in the $i$-th cell. As in the closed case, the surgery requires the circle $\mathbb{S}^1(\eps)$ to be small compared to this ball, namely $\eps\le c\,(\kappa_ia_i^m)^{1/(m-2)}$, see Lemma~\ref{lem:cap}. The quantity $\kappa_ia_i^m$ tends to infinity along the cells as soon as $\sigma>2/m$, so that a single circle radius $\eps$ can be used for all cells. After the surgery we obtain a complete manifold $(M_0^{m+1},g_0)$ with $\Ric\ge0$ and volume growth of order $R^m$, together with a proper map onto the $(m-1)$-dimensional union of the cell boundaries whose fibers at distance $r$ to a fixed base point have diameter of order $r^\sigma$, see Proposition~\ref{prop:seed}.

\emph{Step 2: a conformal change and warping with $\mathbb{S}^3$.} Now we have $(M_0^{m+1},g_0)$ with a proper map onto the $(m-1)$-dimensional union of the cell boundaries. The fibers of this map are not yet uniformly bounded. To make them bounded we replace $g_0$ by $e^{2u}g_0$ with $e^{u}=H^{\alpha}$, where $H$ is a positive superharmonic function obtained from the Green function. $H(x)$ is comparable to $r^{2-m}$, where $r=\dist_{g_0}(x,p)$ and $p$ is a base point of $M_0$. We can not hope this conformal change to preserve nonnegative Ricci curvature so we compensate for it by warping with $\mathbb{S}^3$. Consider a warped product metric
\[
 G=e^{2u}g_0+\eta^2e^{-2\beta u}g_{\mathbb{S}^3},\quad \beta=(m-1)/3,
\]
on $M_0\times \mathbb{S}^3$. The $\beta$ is chosen so that the Hessian of $u$ cancels in the computation of $\Ric_G$, and for $\alpha=3/((m-1)(m+2))$ the remaining terms will be nonnegative, see Section~\ref{sec:metricG}.

\emph{Step 3: width and volume.} With respect to $G$ the fibers at distance $r$ have diameter of order $r^{\sigma-s}$, which is bounded if $\sigma<s$, where $s=(m-2)\alpha$. The product of the map of Step~1 with the identity of $\mathbb{S}^3$ then shows that $\UW_{m+2}<\infty$. The volume growth of $G$ has exponent $(m-2s)/(1-s)$, which is larger than $k=m+2$ exactly when $s>2/m$. The two requirements $2/m<\sigma<s$ can be met if and only if $s>2/m$, that is, $m^2-8m+4>0$, that is, $m\ge8$. This is the reason for the restriction $k\ge10$. One can take a product with a flat torus to get all dimensions $n\ge k+2$.

\subsection{Idea of the proof of linear growth}

The proof of Theorem~\ref{thm:linear} also has three steps. With $\UW_1(M)<\infty$ the manifold admits a continuous map into a one dimensional simplicial complex, which is a graph, with uniformly bounded fibers. First, we show a map from $M$ to a graph with bounded fibers must induce the trivial homomorphism of fundamental groups, and therefore lifts to a map into a tree. In the noncompact case this fact uses the fact that a complete manifold with $\Ric\ge0$ have at most two ends, which is a consequence of the splitting theorem \cite{CheegerGromoll}, while in the closed case it uses $H^1(M;\R)=0$.
Second, the tree structure and the excess estimate of Abresch--Gromoll \cite{AbreschGromoll} imply that every ball $B(p,R)$ lies in the neighborhood of radius $10^n\delta$ of a single minimizing geodesic, for every $\delta>\UW_1(M)$, see Lemma~\ref{lem:tube}. Third, this neighborhood is covered by roughly $R/\UW_1(M)$ balls of radius comparable to $\UW_1(M)$, and the volume of each of them is bounded by Proposition~\ref{prop:codim1}. In dimension three, the closed case with $H^1(M;\R)\ne0$ is reduced to Theorem~\ref{thm:perelman} by the splitting theorem.

This argument is related to the proof of linear volume growth for three-manifolds with $\Ric\ge0$ and $\Sc\ge1$ by Chodosh--Li--Stryker \cite{ChodoshLiStryker}. There, positive scalar curvature is used to produce separating surfaces of bounded diameter, which is the kind of information contained in a $\UW_1$ bound, and nonnegative Ricci curvature is then used to bound the volume between consecutive surfaces. %Theorem~\ref{thm:linear} shows that a bound on the codimension-two width $\UW_1$ really plays the role of positive scalar curvature geometrically in dimension three. 

\begin{comment}
\subsection{Organization of the paper}
The sections follow the order of the introduction. Section~\ref{sec:widths} recalls the definition of the Urysohn widths and proves the cube lemma, a version of the Lebesgue covering lemma from which all lower bounds for widths in this paper are derived.
Section~\ref{sec:spheres} proves Theorem~\ref{thm:closed-examples}(i). Section~\ref{sec:surgery} describes the circle surgery over a base divided into star-shaped cells and proves Theorem~\ref{thm:closed-examples}(ii).
Section~\ref{sec:noncompact} proves Theorem~\ref{thm:noncompact-example}. Section~\ref{sec:collapsed} contains the volume bounds. It first constructs cubes in manifolds that are close to noncollapsed limits and proves the local width estimate, and then proves Proposition~\ref{prop:codim1}, Theorems~\ref{thm:linear}, \ref{thm:dim3} and~\ref{thm:nc}, and Corollary~\ref{cor:equiv}. Appendix~\ref{sec:warped} contains the smoothing lemma for warping functions used in Sections~\ref{sec:spheres} and~\ref{sec:surgery}.
\end{comment}

\subsection{Notations}
The letters $c$ and $C$ denote positive constants whose values may change from line to line, and their dependence on parameters is indicated by subscripts or parentheses. We write $A\asymp B$ if $cB\le A\le CB$, where the constants do not depend on the fixed quantities or quantities tends to a limit. For example, the parameter $\eps\to0$, or the radius $R\to\infty$. We denote by $\omega_n$ the volume of the unit ball in $\R^n$.
\subsection{Acknowledgements}
The author thanks Prof. Song Sun and Prof. Guofang Wei for suggesting Question~\ref{q:main}, Yujie Wu for explaining the proof of \cite{OpenAI} and suggestion on the first draft, and Aditya Kumar for discussions on \cite{Perelman} and Voronoi cells. The ChatGPT account was provided by the ChatGPT for academic Researchers Program. 
\subsection{AI use disclosure}
The present work is obtained in long conversations with ChatGPT 6 Pro. The summary of the dialog was reorganized, rewritten and expanded by Claude Fable 5.2, which was also used to simplify several constructions and proofs under the author's guidance. The author reviewed and revised the generated text line by line and simplified some arguments. In particular, the author has verified all statements and proofs, and remains fully responsible for all results. 
\tableofcontents

\section{Basic estimates of Urysohn width}\label{sec:widths}

This section recalls the definition and the elementary properties of Urysohn widths, and proves the lemma from which all lower bounds for widths in this paper are derived.

\subsection{Urysohn widths}\label{sec:width-conventions}

A \emph{polyhedron} is the geometric realization of a simplicial complex, and its dimension is the supremum of the dimensions of its simplices. Let $(X,\dist)$ be a metric space, and let $F:X\to K$ be a continuous map to a polyhedron. The \emph{fibers} of $F$ are the preimages $F^{-1}(y)$, $y\in K$, whose diameters are measured with the metric $\dist$ of $X$. We define the Urysohn $k$-width as
\[
 \UW_k(X)=\inf_{F:X\to K^k}\ \sup_{y\in K^k}\diam_XF^{-1}(y),
\]
where the infimum is taken over all continuous maps to polyhedra of dimension at most $k$. We use the following elementary properties.
\begin{enumerate}[label=\textup{(W\arabic*)}]
\item\label{W1} $\UW_{k+1}(X)\le\UW_k(X)$, and $\UW_0(X)=\diam X$ if $X$ is connected.
\item\label{W2} If $A\subset X$ carries the restriction of the metric of $X$, then $\UW_k(A)\le\UW_k(X)$.
\item\label{W3}$\UW_k(X,\lambda\dist)=\lambda\UW_k(X,\dist)$ for $\lambda>0$. If $\dist'$ is a second metric on $X$ with $\Lambda^{-1}\dist\le\dist'\le\Lambda\dist$, then $\Lambda^{-1}\UW_k(X,\dist)\le\UW_k(X,\dist')\le\Lambda\UW_k(X,\dist)$.
\end{enumerate}
When $A\subset X$, the width $\UW_k(A)$ is computed with the restriction of the ambient distance $\dist$ to $A$. 

\subsection{The cube lemma}\label{sec:cubes}

For $L>0$ and an integer $j\ge1$ let $Q=[0,L]^j$, and denote the opposite pair of faces by
\[
 F_a^-\defeq \{x\in Q:x_a=0\},\quad F_a^+\defeq \{x\in Q:x_a=L\} ,\quad 1\le a\le j.
\]
 The following lemma is a version of the Lebesgue covering lemma. It is the source of all lower bounds for widths in this paper.

\begin{lemma}\label{lem:cube}
Let $X$ be a metric space and let $q:Q=[0,L]^j\to X$ be a continuous map such that
\[
 \dist_X(q(F_a^-),q(F_a^+))\ge d>0 \quad\text{for }1\le a\le j .
\]
Then $\UW_{j-1}(X)\ge d$. The map $q$ is not required to be injective.
\end{lemma}

For $X=Q$ and $q$ the identity, the lemma says that every continuous map from the cube $[0,L]^j$ to a polyhedron of dimension at most $j-1$ has a fiber of diameter at least $L$. This is the large fiber lemma by Guth \cite{GuthMetaphors}. The proof below is in the same spirit as that of the large fiber lemma. We record the proof for the reader's convenience. 

\begin{proof}
For the sake of contradiction, suppose that there is a continuous map $f:X\to K$ to a polyhedron of dimension at most $j-1$ such that the fibers of $f$ have diameter less than $d$. Put $h=f\circ q:Q\to K$. For each index $a$ the compact sets $h(F_a^-)$ and $h(F_a^+)$ are disjoint, since a common point would be the image of two points at distance at least $d$ in the same fiber of $f$. Hence every point in the compact set $h(Q)$ has an open neighborhood which, for every $a$, is disjoint from $h(F_a^-)$ or from $h(F_a^+)$. Since $h(Q)$ is a compact subset of a polyhedron of dimension at most $j-1$, its covering/topological dimension is at most $j-1$, and the cover of $h(Q)$ by these neighborhoods has a finite open refinement so that every point lies in at most $j$ sets in the refined cover.

Pulling the refined cover back by $h$ gives a finite open cover $\{U_\nu\}$ of $Q$ such that every point lies in at most $j$ of the sets and no $U_\nu$ meets both opposite faces $F_a^-$, $F_a^+$. For each $\nu$ define $z_\nu\in Q$ by letting its $a$-th coordinate be $0$ if $U_\nu$ meets $F_a^-$, $L$ if $U_\nu$ meets $F_a^+$, and $L/2$ otherwise. Let $\{\lambda_\nu\}$ be a partition of unity subordinate to $\{U_\nu\}$ and put
\[
 H(x)=\sum_\nu\lambda_\nu(x)z_\nu .
\]
The map $H:Q\to Q$ sends every face of $Q$ into itself. For $j\ge2$ consider the straight-line homotopy from the identity to $H$, $H_s\defeq (1-s)x+sH(x)$. Then $H_s$ maps every face into itself, because the faces are convex, and hence it maps $\partial Q$ into $\partial Q$. Note that $\partial Q$ is a topological sphere, and $H$ is homotopic to the identity, so $H|_{\partial Q}$ has degree one, hence $H$ is surjective. For $j=1$ surjectivity follows from the intermediate value theorem. On the other hand, at each point at most $j$ of the coefficients $\lambda_\nu$ are nonzero, so the image of $H$ lies in a finite union of convex hulls of at most $j$ points, which has empty interior in $\R^j$, a contradiction.
\end{proof}

In the applications the cube in $X$ is the preimage of a cube in a Euclidean space under a Lipschitz map.

\begin{corollary}\label{cor:cube-chart}
Let $X$ be a metric space and let $u:X\to\R^j$ be a $\Lambda$-Lipschitz map. If $u$ restricts to a homeomorphism from a subset of $X$ onto a cube whose edges have length at least $d$, then $\UW_{j-1}(X)\ge d/\Lambda$.
\end{corollary}

\begin{proof}
Let $q:Q\to X$ be the inverse of this homeomorphism, composed with an affine map of $\R^j$ which maps $Q$ onto the cube. If $x\in q(F_a^-)$ and $x'\in q(F_a^+)$, then $u(x)$ and $u(x')$ lie on opposite faces of the cube, so $|u(x)-u(x')|\ge d$. It follows $\dist_X(x,x')\ge d/\Lambda$, and the claim follows from Lemma~\ref{lem:cube}.
\end{proof}

\section{Spheres with small volume and large widths}\label{sec:spheres}

In this section we prove Theorem~\ref{thm:closed-examples}(i), which is essentially constructing the following example. Fix $n\ge3$ and put $m=n-2\ge1$. 
\begin{theorem}\label{thm:spheres}
There are constants $\eps_0,c,C>0$ depending only on $n$ such that for $\eps\in(0,\eps_0)$ there exist smooth Riemannian metrics $g_\eps$ on $\mathbb{S}^n$, with $\Ric_{g_\eps}\ge\frac1{512}\,g_\eps$ and with the following estimates for $F_\eps=\log ^{1/4} (e^4/\eps^2)$:
\begin{align}
 1\le\diam(\mathbb{S}^n,g_\eps)&\le1+CF_\eps^{-1},\label{eq:sph-diam}\\
 cF_\eps^{-1}\le\UW_j(\mathbb{S}^n,g_\eps)&\le CF_\eps^{-1} \quad(1\le j\le n-2),\label{eq:sph-w1}\\
 c\,\eps F_\eps\le\UW_{n-1}(\mathbb{S}^n,g_\eps)&\le C\eps F_\eps,\label{eq:sph-w2}\\
 c\,\eps F_\eps^{-(n-2)}\le\Vol(\mathbb{S}^n,g_\eps)&\le C\eps F_\eps^{-(n-2)}. \label{eq:sph-vol}
\end{align}
Consequently,
$cF_\eps\le P(\mathbb{S}^n,g_\eps)/\Vol(\mathbb{S}^n,g_\eps)\le CF_\eps$.
\end{theorem}
For $n=3$ the estimates read $\UW_1\asymp F_\eps^{-1}$, $\UW_2\asymp\eps F_\eps$ and $\Vol\asymp\eps F_\eps^{-1}$. Theorem~\ref{thm:closed-examples}(i) follows from this construction, because the metrics $g_\eps$ satisfy $\Ric_{g_\eps}\ge\frac1{512}\,g_\eps$, and $g_\eps$ has bounded diameter and $P(\mathbb{S}^n,g_\eps)/\Vol(\mathbb{S}^n,g_\eps)\ge cF_\eps\to\infty$ as $\eps\to0$.

In the remainder of this section we finish the construction of this example.

\subsection{The warping functions}

The metric will have the form
\begin{equation}\label{eq:sph-form}
  g=dt^2+a(t)^2d\theta^2+b(t)^2g_{\mathbb{S}^m}
\end{equation}
on $[0,L]\times\mathbb{S}^1\times\mathbb{S}^m$, where $a>0$ on $[0,L)$, $b>0$ on $(0,L]$ and $b(0)=a(L)=0$. The sphere $\mathbb{S}^m$ collapses at $t=0$ and the circle collapses at $t=L$, so that the total space is $\mathbb{S}^n$, as for the round metric $dt^2+\cos^2t\,d\theta^2+\sin^2t\,g_{\mathbb{S}^m}$ with $L=\frac\pi2$. The metric \eqref{eq:sph-form} is smooth on $\mathbb{S}^n$ if $a$ is a smooth even function and $b$ is a smooth odd function of $t$ with $b'(0)=1$ near $t=0$, and if $a$ is a smooth odd function with derivative one and $b$ is a smooth even function of $\tau=L-t$ near $\tau=0$, see \cite{PetersenBook}*{Section~1.4}. The Ricci tensor of \eqref{eq:sph-form} is diagonal with respect to $\partial_t$, the circle $\partial_\theta$ and any $\partial_\omega$ tangent to $\mathbb{S}^m$. We write $\Ric_{tt}$, $\Ric_{\theta\theta}$ and $\Ric_{\omega\omega}$ for Ricci tensor evaluated on unit vectors in these directions. By \cite{PetersenBook}*{Section~4.2},
\begin{equation}\label{eq:sph-ricci}
\begin{aligned}
 \Ric_{tt}&=\left(-\frac{a''}a-\frac{b''}b\right)+(m-1)\left(-\frac{b''}b\right),\\
 \Ric_{\theta\theta}&=\left(-\frac{a''}a-\frac{a'b'}{ab}\right)+(m-1)\left(-\frac{a'b'}{ab}\right),\\
 \Ric_{\omega\omega}&=\left(-\frac{b''}b-\frac{a'b'}{ab}\right)+(m-1)\,\frac{1-(b')^2}{b^2}.
\end{aligned}
\end{equation}
The second summands are nonnegative whenever
\begin{equation}\label{eq:sph-signs}
 a'\le0,\quad 0\le b'\le1,\quad b''\le0.
\end{equation}

\paragraph{\bf The core $0\le t\le1$.}
Let $\alpha=\frac14$ and $\delta=\eps^2$. For $0\le r\le1$ put
\[
 \xi(r)=r^2+\delta^2,\quad s(r)=4-\tfrac12\log\xi(r)=\log\frac{e^4}{\sqrt{r^2+\delta^2}},\quad  f(r)=s(r)^\alpha,\quad f(0)=F_\eps,
\]
and
\begin{equation}\label{eq:core}
 a(r)=\eps f(r),\quad b(r)=\frac{r f(r)}{F_\eps}.
\end{equation}
Since $\xi\le2$ we have $s>3$. The function $f$ is a smooth, positive, even function of $r$. Hence $a$ is also positive and even, $b$ is odd with $b'(0)=1$, and \eqref{eq:sph-form} with $t=r\in[0,1]$ satisfies the smoothness condition at $t=0$.

Let $\mu=f'/f=-\alpha r/(\xi s)$. Then $a'/a=\mu$ and $b'/b=r^{-1}+\mu$,
and
\[
 \frac{a''}a=\mu'+\mu^2,\quad \frac{b''}b=\mu'+\frac{2\mu}r+\mu^2,\quad \mu'=-\alpha\left(\frac{\delta^2-r^2}{\xi^2s}+\frac{r^2}{\xi^2s^2}\right).
\]
Inserting these formulas into \eqref{eq:sph-ricci} we obtain for the first summands
\begin{align}
 -\frac{a''}a-\frac{a'b'}{ab}
   &=-\mu'-\frac\mu r-2\mu^2=\frac{2\alpha\delta^2}{\xi^2s}+\frac{\alpha(1-2\alpha)r^2}{\xi^2s^2},\label{eq:core-theta}\\
 -\frac{b''}b-\frac{a'b'}{ab}
   &=-\mu'-\frac{3\mu}r-2\mu^2 =\frac{2\alpha\delta^2}{\xi^2s} +\frac{\alpha(1-2\alpha)r^2}{\xi^2s^2}+\frac{2\alpha}{\xi s},\label{eq:core-omega}\\
 -\frac{a''}a-\frac{b''}b
   &=-2\mu'-\frac{2\mu}r-2\mu^2 =\frac{4\alpha\delta^2}{\xi^2s}+\frac{2\alpha(1-\alpha)r^2}{\xi^2s^2}.\label{eq:core-t}
\end{align}
Since $2s\ge1$, each of \eqref{eq:core-theta}--\eqref{eq:core-t} is at least $\alpha(1-2\alpha)/(\xi s^2)$. The function $\xi\mapsto\xi\,(4-\tfrac12\log\xi)^2$ is increasing on $(0,2]$ and is less than $32$ there. Hence
\begin{equation}\label{eq:core-bound}
 \text{each of \eqref{eq:core-theta}--\eqref{eq:core-t} is at least }
 \frac{\alpha(1-2\alpha)}{32}=\frac1{256} \quad\text{on }[0,1].
\end{equation}
To bound the Ricci curvature it remains to show the second summands are nonnegative. It suffices to note that the conditions \eqref{eq:sph-signs} hold on the core. Indeed, 
\[
 a'=\mu a\le0,\quad b'=\frac f{F_\eps}\left(1-\frac{\alpha r^2}{\xi s}\right)\in(0,1], \quad {b''}=-\alpha b\left(\frac{3\delta^2+r^2}{\xi^2s}+\frac{(1-\alpha)r^2}{\xi^2s^2}\right)\le0 .
\]
By \eqref{eq:sph-ricci}, the three Ricci curvatures of the core are at least $1/256$ for every $m\ge1$.

\paragraph{\bf The cap $1\le t\le L$.}
To close up the core and use the smoothing lemma, we seek for polynomials that agree with $a(1)$, $b(1)$ up to first derivatives. Let $a_1=a(1)$, $b_1=b(1)$ and $\mu_1=\mu(1)$, so that $a'(1)=\mu_1a_1$ and $b'(1)=(1+\mu_1)b_1$. Since $\xi(1)\ge1$ and $s(1)>3$, we have $-\frac1{12}<\mu_1<0$. Let
\[
 \tau_1=\frac{3a_1}{2-\mu_1a_1},
\]
and $ L=1+\tau_1$. For $1\le t\le L$ define, with $\tau=L-t$,
\begin{equation}\label{eq:cap}
 \tilde a(t)=\tau-\frac{1+\mu_1a_1}{3\tau_1^2}\,\tau^3,\quad
 \tilde b(t)=b_1\left(1+\frac{1+\mu_1}{2\tau_1}\,(\tau_1^2-\tau^2)\right).
\end{equation}
As functions of $\tau$, $\tilde a$ is odd and has derivative one at $\tau=0$ and $\tilde b$ is even and positive. Hence the smoothness condition at $t=L$ holds. At $t=1$, that is, at $\tau=\tau_1$, the values of $\tilde a$, $\tilde a'$, $\tilde b$, $\tilde b'$ given by \eqref{eq:cap} are $a_1$, $\mu_1a_1$, $b_1$, $(1+\mu_1)b_1$, and they agree with those of the core. On the cap,
\[
 \tilde a'=-1+(1+\mu_1a_1)\frac{\tau^2}{\tau_1^2}\le\mu_1a_1<0,\quad
 0\le\tilde b'=(1+\mu_1)\,b_1\,\frac\tau{\tau_1}\le b_1<1,\quad
 \tilde b''=-\frac{(1+\mu_1)\,b_1}{\tau_1}<0 ,
\]
so the conditions \eqref{eq:sph-signs} hold, and $0\le\tilde a\le a_1$ and $b_1\le\tilde b\le2b_1$. Moreover
\[
 -\frac{\tilde a''}{\tilde a}=\frac{2(1+\mu_1a_1)}{\tau_1^2-\frac13(1+\mu_1a_1)\tau^2}\ge\frac1{\tau_1^2},\quad
 -\frac{\tilde b''}{\tilde b}=\frac{(1+\mu_1)\,b_1}{\tau_1\,\tilde b}\ge\frac1{3\tau_1},\quad
 -\frac{\tilde a'\tilde b'}{\tilde a\tilde b}\ge0 .
\]
Since $\tau_1\le\frac32a_1\le3\eps$, the first summands in \eqref{eq:sph-ricci} are at least $1$ for small $\eps$. Hence the Ricci curvatures of the cap are at least $1$ for every $m\ge1$.

\paragraph{\bf Gluing and smoothing.}
Let $\bar a,\bar b:[0,L]\to[0,\infty)$ be the same as $a$, $b$ in \eqref{eq:core} for $t=r\in[0,1]$ and the same as $\tilde a$, $\tilde b$ in \eqref{eq:cap} for $t\in[1,L]$. They are $C^1$ on $(0,L)$ and smooth on $[0,1]$, $[1,L]$.

We perform the smoothing procedure Lemma~\ref{lem:smoothing} at $t_0=1$ on the interval $I=(\frac34,1+\frac12\tau_1)$ to $\Ric_{tt}-\frac1{512}$, $\Ric_{\theta\theta}-\frac1{512}$ and $\Ric_{\omega\omega}-\frac1{512}$ as in \eqref{eq:sph-ricci}.  Then we obtain smooth functions $a_\eps,b_\eps$ on $[0,L]$ such that
\begin{equation}\label{eq:sph-smoothed}
 a_\eps=\bar a,\ b_\eps=\bar b\ \text{ outside }I,
 \quad
 \tfrac12\bar a\le a_\eps\le2\bar a,\quad
 \tfrac12\bar b\le b_\eps\le2\bar b,
\end{equation}
and such that the metric
\[
 g_\eps=dt^2+a_\eps(t)^2d\theta^2+b_\eps(t)^2g_{\mathbb{S}^m}
\]
is a smooth metric on $\mathbb{S}^n$ with $\Ric_{g_\eps}\ge\frac1{512}\,g_\eps$. The size of the interval on which the functions are changed depends on $\eps$. Note that $g_\eps$ need not have uniformly bounded curvature in $\eps$.

\subsection{Size of the warping functions}

\begin{lemma}\label{lem:sph-scales}
Let $r_\eps=\eps F_\eps$. For small $\eps$ the following holds, with constants depending only on $n$.
\begin{enumerate}[label=\textup{(\roman*)}]
\item $a_\eps\le2\eps F_\eps$ and $b_\eps\le C/F_\eps$ on $[0,L]$.
\item $b_\eps=\bar b\ge c/F_\eps$ on $[\frac14,\frac34]$.
\item $cr_\eps\le a_\eps=\bar a\le Cr_\eps$ and $cr_\eps\le b_\eps=\bar b\le Cr_\eps$ on $[\frac12r_\eps,2r_\eps]$.
\end{enumerate}
\end{lemma}

\begin{proof}
(i) On the core, $f\le F_\eps$ gives $\bar a\le\eps F_\eps$, and $\bar b\le F_\eps^{-1}\sup_{0<r\le1}r(4+\log(1/r))^{1/4}\le C/F_\eps$. On the cap, $\bar a\le a_1\le2\eps$ and $\bar b\le2b_1\le C/F_\eps$. It suffices to use \eqref{eq:sph-smoothed}.

(ii) For $\frac14\le r\le\frac34$ we have $\bar b=rf/F_\eps\ge\frac14\,3^{1/4}/F_\eps$.

(iii)  Note that $s(0)=4-2\log\eps $. For $\frac12r_\eps\le r\le2r_\eps$ we have $r\ge\eps\ge\delta$, hence $r^2\le\xi\le2r^2$ and
\[
 s(r)=4-\log r+O(1)=-\log\eps-\log F_\eps+O(1).
\]
Since $\log F_\eps=O(\log(-\log \eps))$, it follows that $s(r)/s(0)\to\frac12$ and $f(r)/F_\eps\to2^{-1/4}$ uniformly on this interval. Therefore, $\bar a=\eps f\asymp\eps F_\eps$ and $\bar b=rf/F_\eps\asymp r\asymp r_\eps$.
\end{proof}

\subsection{Diameter and volume}
The function $t:\mathbb{S}^n\to[0,L]$ is $1$-Lipschitz for $g_\eps$ and $L\ge1$, so $\diam(\mathbb{S}^n,g_\eps)\ge1$. Conversely, two points can be joined by a curve constant in $\theta$ and in $\mathbb{S}^m$ of length at most $L$, followed by a curve in some level set of $t$. Any level set of $t$ is a product of $\mathbb S^1$ of radius $ a_\eps$ and  $\mathbb{S}^m$ of radius $b_\eps$, and its intrinsic diameter is at most $\pi(a_\eps+b_\eps)\le C/F_\eps$ by Lemma~\ref{lem:sph-scales}(i). Since $L=1+\tau_1\le1+C\eps$, this proves \eqref{eq:sph-diam} by triangle inequality.

Let $\bar g$ be the metric \eqref{eq:sph-form} with the functions $\bar a,\bar b$. The contribution of the core to the volume is
\[
 2\pi\Vol(\mathbb{S}^m)\,\frac{\eps}{F_\eps^m}\int_0^1r^mf(r)^{m+1}\,dr ,
\]
and the integral is bounded above and below independently of $\eps$. Indeed, it is bounded above as $f(r)\le(4+\log(1/r))^{1/4}$, and below because $f\ge3^{1/4}$ on $[\frac12,1]$. On the other hand, the contribution to the volume of the cap is at most $2\pi\Vol(\mathbb{S}^m)\,a_1(2b_1)^m\tau_1\le C\eps^2F_\eps^{-m}$. By \eqref{eq:sph-smoothed} the volumes of $g_\eps$ and $\bar g$ differ only by a factor of at most $2^n$. This proves \eqref{eq:sph-vol}.

\subsection{Upper bounds for the widths}

The fibers of $t:\mathbb{S}^n\to[0,L]$ are the level sets of $t$, whose diameter is at most $C/F_\eps$ as shown above. Hence $\UW_1(\mathbb{S}^n,g_\eps)\le C/F_\eps$, and by the monotonicity \ref{W1}, the same bound holds for $\UW_j$, $j\ge1$.

Next, we improve the bound on $\UW_{n-1}$. We use the quotient by the circle action. Let $D^{m+1}_L$ be the closed ball of radius $L$ in $\R^{m+1}$. Consider the map
\[
 \mathbb{S}^n\longrightarrow D^{m+1}_L,\quad (t,\theta,\omega)\longmapsto t\omega,
\]
which is obviously continuous. Its fibers are either the circles $\{(t,\theta,\omega):\theta\in \mathbb{S}^1\}$ of length $2\pi a_\eps(t)$ or points when $t=L$. By Lemma~\ref{lem:sph-scales}(i) their diameters are bounded by $2\eps\pi F_\eps$. Since $D^{m+1}_L$ is a polyhedron of dimension $m+1=n-1$, we get $\UW_{n-1}(\mathbb{S}^n,g_\eps)\le2\pi\eps F_\eps$.

\subsection{Lower bounds for the widths}

The lower bounds follow from the cube lemma, in particular Corollary~\ref{cor:cube-chart}. Let $0<t_-<t_+<L$, and
\[
 \hat a(t)=\tfrac12\min\{\bar a(t),\bar a(t_+)\},\quad \hat b(t)=\tfrac12\min\{\bar b(t),\bar b(t_-)\}.
\]
By \eqref{eq:sph-signs}, $\bar a$ is nonincreasing, $\bar b$ is nondecreasing and satisfies $\bar b'\le1$. Hence $\hat a$ is a constant on $[0,t_+]$, $\hat b$ is a constant on $[t_-,L]$ and $|\hat b'|\le\frac12$, and $\hat a(L)=\hat b(0)=0$. If the $t_+$ can be chosen so that $|\bar a'|\le1$ on $[t_+,L]$, then $|\hat a'|\le\frac12$. We see that the map
\[
 u:\mathbb{S}^n\to\R^n,\quad u(t,\theta,\omega)=\left(t,\ \hat a(t)\sin\theta,\ \hat b(t)\,\omega_1,\dots,\hat b(t)\,\omega_m\right),
\]
where $\omega=(\omega_1,\dots,\omega_{m+1})\in\mathbb{S}^m\subset\R^{m+1}$, is well defined and continuous. Since $\hat a\le a_\eps$ and $\hat b\le b_\eps$ by \eqref{eq:sph-smoothed},
\[
 |du|^2\le\left(1+(\hat a')^2+(\hat b')^2\right)dt^2+\hat a^2d\theta^2+\hat b^2g_{\mathbb{S}^m}\le2g_\eps ,
\]
so $u$ is $\sqrt2$-Lipschitz. It maps the cube in $\mathbb S^n$
\[
 [t_-,t_+]\times\left[-\tfrac\pi2,\tfrac\pi2\right]\times\left\{\omega\in\mathbb{S}^m:\ \omega_{m+1}>0,\ |\omega_l|\le\tfrac1{2\sqrt m}\text{ for }l\le m\right\}
\]
homeomorphically onto a cube in $\mathbb R^n$ with edges of lengths $t_+-t_-$, $2\hat a(t_+)$ and $\hat b(t_-)/\sqrt m$, because $\hat a$ and $\hat b$ are constant on $[t_-,t_+]$. By Corollary~\ref{cor:cube-chart},
\begin{equation}\label{eq:sph-lower-top}
 \UW_{n-1}(\mathbb{S}^n,g_\eps)\ge c\,\min\{t_+-t_-,\ \bar a(t_+),\ \bar b(t_-)\}.
\end{equation}
If we omit the coordinate $\hat a(t)\sin\theta$ in $u$, the assumption on $\bar a'$ is no longer needed, and the same argument with $\theta=0$ gives
\begin{equation}\label{eq:sph-lower}
 \UW_{n-2}(\mathbb{S}^n,g_\eps)\ge c\,\min\{t_+-t_-,\ \bar b(t_-)\}.
\end{equation}

For $t_-=\frac14$ and $t_+=\frac34$, Lemma~\ref{lem:sph-scales}(ii) and \eqref{eq:sph-lower} give $\UW_{n-2}(\mathbb{S}^n,g_\eps)\ge c/F_\eps$, and by \ref{W1} the same lower bound holds for $\UW_j$ with $1\le j\le n-2$. Together with the upper bound this proves \eqref{eq:sph-w1}.

For $t_-=r_\eps$ and $t_+=2r_\eps$ we have $\bar a(t_+)\ge cr_\eps$ and $\bar b(t_-)\ge cr_\eps$ by Lemma~\ref{lem:sph-scales}(iii). Moreover $|\bar a'|\le1$ on $[r_\eps,L]$ as we can see this on both parts. On the core, we have 
$$|a'|=|\mu|a\le\eps F_\eps/(4rs)\le\frac1{12}$$
for $r\ge r_\eps$, and on the cap $|\tilde a'|\le1$. Hence \eqref{eq:sph-lower-top} implies $\UW_{n-1}(\mathbb{S}^n,g_\eps)\ge cr_\eps=c\,\eps F_\eps$. Together with the upper bound, we have proven \eqref{eq:sph-w2}. This completes the proof of Theorem~\ref{thm:spheres}.

\begin{remark}\label{rem:which-fails}
The key machinery is that the widths of $(\mathbb{S}^n,g_\eps)$ are attained in different regions. The widths $\UW_1,\dots,\UW_{n-2}$ are attained where $t\approx 1$. There the $\mathbb S^m$ has radius of order $F_\eps^{-1}$ and the $\mathbb S^1$ has radius of order $\eps$. The width $\UW_{n-1}$ is attained near $t=\eps F_\eps$, where all directions have size of order $\eps F_\eps$. The product of the widths is therefore of order $\eps F_\eps^{-(n-3)}$, whereas the volume, which is the integral of $a_\eps b_\eps^{\,n-2}$, is of order $\eps F_\eps^{-(n-2)}$. However, for $n=3$ the inequality (U) holds for all closed manifolds with $\Ric\ge0$, see Theorem~\ref{thm:dim3}.
\end{remark}

\section{Surgery over star-shaped cells}\label{sec:surgery}

In this section we complete the construction for Theorem~\ref{thm:closed-examples}(ii) and Theorem~\ref{thm:noncompact-example}. We start from a product $\mathbb{S}^1(\eps)\times B$ of a small circle with an $m$-dimensional base that is divided into cells, and perform a surgery along the circle over the center of each cell. The local model is the construction of Sha--Yang \cite{ShaYang}, and we use it in the explicit form of M\'aximo--Reiser--Semola \cite{MRS}*{Proof of Lemma~3.1} and add the estimates needed for the width bounds. The general construction is Proposition~\ref{prop:surgery}. It is applied to round spheres in Section~\ref{sec:closed-volume} and to the Euclidean space (with a metric so that it is the graph of a convex function) in Section~\ref{sec:noncompact}.

\subsection{The local model}

For $\kappa>0$ and $a>0$ with $a\sqrt\kappa<\pi/2$, let $B^m_\kappa(a)$ be the ball of radius $a$ in the round $m$-sphere of curvature $\kappa$. In polar coordinates $(\rho,\omega)\in(0,a)\times \mathbb{S}^{m-1}$ its metric is $d\rho^2+\kappa^{-1}\sin^2(\sqrt\kappa\rho)\,g_{\mathbb{S}^{m-1}}$.

\begin{lemma}\label{lem:cap}
For every integer $m\ge3$ there are constants $c_m,C_m>0$ with the following property. Let $\kappa,a,\eps>0$ satisfy
\begin{equation}\label{eq:threshold}
 a\sqrt\kappa\le\tfrac14, \quad  \eps\le c_m\left(\kappa a^m\right)^{1/(m-2)} .
\end{equation}
Then there are $T>0$ and smooth functions $h,f:[0,T]\to[0,\infty)$ such that
\begin{equation}\label{eq:cap-metric}
 g_{\mathrm{cap}}=dt^2+h(t)^2d\theta^2+f(t)^2g_{\mathbb{S}^{m-1}}, \quad 0\le t\le T,
\end{equation}
is a smooth Riemannian metric on $D^2\times \mathbb{S}^{m-1}$, in which the circle collapses at $t=0$, with the following properties.
\begin{enumerate}[label=\textup{(\alph*)}]
\item $\Ric_{g_{\mathrm{cap}}}\ge0$, and $\Ric_{g_{\mathrm{cap}}}>0$ on a nonempty open set.
\item For $t$ close to $T$ we have $h(t)=\eps$ and $f(t)=\kappa^{-1/2}\sin(\sqrt\kappa\,(a-T+t))$. Thus a neighborhood of the boundary is isometric to the product of $\mathbb{S}^1(\eps)$ with a neighborhood of the boundary of $B^m_\kappa(a)$.
\item $T\le C_ma$ and $\Vol(g_{\mathrm{cap}})\le C_m\,\eps\,a^m$.
\item The map
\begin{equation}\label{eq:projection}
 D^2\times \mathbb{S}^{m-1}\longrightarrow\overline{B^m_\kappa(a)}, \quad (t,\theta,\omega)\longmapsto \left(\kappa^{-1/2}\arcsin(\sqrt\kappa\,f(t)),\,\omega\right),
\end{equation}
written in polar coordinates of $B^m_\kappa(a)$, is continuous and $C_m$-Lipschitz, and near the boundary it agrees with the projection of $\mathbb{S}^1(\eps)\times B^m_\kappa(a)$ to $B^m_\kappa(a)$. Its image does not contain the center of the ball. The fibers of this map are the circles $\{(t,\theta,\omega):\theta\in \mathbb{S}^1\}$, of length at most $2\pi\eps$, for $t>0$, and single points for $t=0$.
\end{enumerate}
\end{lemma}

By (b), if a Riemannian manifold contains an isometric copy of $\mathbb{S}^1(\eps)\times B^m_\kappa(a')$ with $a'>a$, then replacing $\mathbb{S}^1(\eps)\times B^m_\kappa(a)$ by $(D^2\times \mathbb{S}^{m-1},g_{\mathrm{cap}})$ gives a smooth Riemannian manifold. As before, we call $(D^2\times \mathbb{S}^{m-1},g_{\mathrm{cap}})$ a \emph{cap}.

\begin{proof}
By scaling we may assume $\kappa=1$, so that $a\le\frac14$. The Ricci curvatures of a metric of the form \eqref{eq:cap-metric} are
\begin{equation}\label{eq:cap-ricci}
\begin{aligned}
 \Ric_{tt}&=-\frac{h''}h-(m-1)\frac{f''}f,\quad
 \Ric_{\theta\theta}=-\frac{h''}h-(m-1)\frac{h'f'}{hf},\\
 \Ric_{\omega\omega}&=(m-2)\frac{1-(f')^2}{f^2}-\frac{f''}f-\frac{h'f'}{hf}.
\end{aligned}
\end{equation}

\emph{Step 1: an explicit solution near the collapsed circle.} Put
\[
 \lambda^2=1-\frac{a^2}2,\quad \nu=\frac{m-2}\lambda ,
\]
so that $m-2<\nu<(m-2)/\lambda^2$. For $0<\delta<1$ let $f_0$ solve
\begin{equation}\label{eq:cap-ode}
 f_0''=\frac{\nu\lambda^2}2\,\delta^{\nu}f_0^{-\nu-1},\quad
 f_0(0)=\delta,\quad f_0'(0)=0.
\end{equation}
Then multiply by $f_0'$ and integrate both sides to derive
\begin{equation}\label{eq:f_0}
     (f_0')^2=\lambda^2\left(1-\left(\frac\delta{f_0}\right)^{\nu}\right).
\end{equation}
Let $h_0=\frac{2\delta}{\nu\lambda^2}\,f_0' $. We have 
\[
h_0'=\left(\frac\delta{f_0}\right)^{\nu+1},\quad h_0''=-(\nu+1)\,\frac{f_0'}{f_0}\,h_0' .
\]
The function $f_0$ is even, $h_0$ is odd and $h_0'(0)=1$, so the metric \eqref{eq:cap-metric} with $(h_0,f_0)$ is smooth at $t=0$. Since $-h_0''/h_0=(\nu+1)f_0''/f_0$ and $h_0'f_0'/(h_0f_0)=f_0''/f_0$, we get from \eqref{eq:cap-ricci}
\begin{align*}
 \Ric_{tt}=\Ric_{\theta\theta}
 &=\left(\nu-(m-2)\right)\frac{f_0''}{f_0}>0,\\
 \Ric_{\omega\omega}
 &=f_0^{-2}\left[(m-2)(1-\lambda^2)+\left((m-2)-\nu\right)\lambda^2\left(\frac\delta{f_0}\right)^{\nu}\right]\ge f_0^{-2}\left[(m-2)-\nu\lambda^2\right]>0,
\end{align*}
where the first inequality uses $f_0\ge\delta$.

\emph{Step 2: transition to a round sphere.} The function $f_0^2+(f_0')^2$ increases from $\delta^2$ to infinity. Let $t_1$ be the time at which it is equal to $1$, and let $\psi\in(0,\frac\pi2)$ be the angle with $f_0(t_1)=\sin\psi$ and $f_0'(t_1)=\cos\psi$. By \eqref{eq:f_0},
\[
 \sin^2\psi=\frac{a^2}2+\lambda^2\left(\frac\delta{\sin\psi}\right)^{\nu} ,
\]
and in particular $\sin\psi\ge a/\sqrt2$. From now on let $\delta\le c_ma^{m/(m-2)}$ with a small constant $c_m$. Then $(\delta/\sin\psi)^\nu\le(\sqrt2\,\delta/a)^{m-2}\le\frac1{16}a^2$, and therefore
\begin{equation}\label{eq:cap-angle}
 \frac{a^2}2\le\sin^2\psi\le\frac{9a^2}{16},\quad\text{so that}\quad \frac a5\le a-\psi\le a .
\end{equation}
Let $T=t_1+a-\psi$, and let $f_1$ be the function on $[0,T]$ which is equal to $f_0$ on $[0,t_1]$ and to $\sin(\psi+t-t_1)$ on $[t_1,T]$, then $f_1$ is a $C^1$ function, and $f_1(T)=\sin a$. On $[t_1,T]$ we have $f_1''<0<f_0''$, and the following comparison 
\begin{equation}\label{eq:cap-compare}
 f_1\le f_0, \quad\frac{f_1'}{f_1}\le\frac{f_0'}{f_0}
\end{equation}
holds. For the second inequality, it suffices to note that $f_1'f_0-f_0'f_1$ vanishes at $t_1$ and its derivative $f_1''f_0-f_0''f_1<0$. Moreover, since $f_0\ge\sin\psi$ on $[t_1,T]$,
\begin{equation}\label{eq:cap-small}
 \frac{f_0''}{f_0}=\frac{\nu\lambda^2}{2f_0^2}\left(\frac\delta{f_0}\right)^{\nu}\le\frac{m-2}{2\sin^2\psi}\left(\frac\delta{\sin\psi}\right)^{\nu}\le\frac{m-2}{16}\quad\text{on }[t_1,T].
\end{equation}
For the pair $(h_0,f_1)$ on $[t_1,T]$ we obtain from \eqref{eq:cap-ricci}, \eqref{eq:cap-compare} and \eqref{eq:cap-small}
\begin{equation}
    \begin{aligned}
         \Ric_{tt}&=-\frac{h_0''}{h_0}+(m-1)>0,\quad
 \Ric_{\theta\theta}\ge-\frac{h_0''}{h_0}-(m-1)\frac{h_0'f_0'}{h_0f_0}  =\left(\nu-(m-2)\right)\frac{f_0''}{f_0}>0,\\
 \Ric_{\omega\omega}&=(m-1)-\frac{h_0'}{h_0}\frac{f_1'}{f_1} \ge(m-1)-\frac{f_0''}{f_0}>0 .\label{eq:sphere-margin}
    \end{aligned}
\end{equation}

Thus the three curvatures of $(h_0,f_1)$ are positive on both sides of $t_1$. By Lemma~\ref{lem:smoothing}, applied on a small interval about $t_1$ to the three curvatures and to the expression $f'$, with the smooth function $h_0$ left unchanged, there is a smooth function $f$ which coincides with $f_1$ outside an arbitrarily small neighborhood of $t_1$ such that the three curvatures of $(h_0,f)$ are positive on $[0,T]$ and $0<f'\le2$ on $(0,T]$. Here we use $0<f_1'\le1$ on $(0,T]$.

\emph{Step 3: making the radius of the circle constant.} Let $\chi$ be a smooth nonincreasing bump function on $[0,T]$ which equals $1$ on $[0,t_1+\frac13(T-t_1)]$ and $0$ on $[t_1+\frac23(T-t_1),T]$, and let $h$ be the function with $h(0)=0$ and $h'=\chi h_0'$. Then $h=h_0$ on $[0,t_1+\frac13(T-t_1)]$, $h'\ge0$ and $h''=\chi'h_0'+\chi h_0''\le0$, and $h$ is constant on $[t_1+\frac23(T-t_1),T]$. Since $h_0(t_1)=2\delta\cos\psi/(\nu\lambda^2)$ and $h\le h_0\le2\delta/(\nu\lambda)$,
\begin{equation}\label{eq:cap-radius}
 c_m\delta\le h(T)\le C_m\delta .
\end{equation}
We see that the function $f$ of Step~2 equals $f_1$ where $h\ne h_0$. Where $h'>0$, it holds
\[
 -\frac{h''}{h'}\ge-\frac{h_0''}{h_0'}=(\nu+1)\frac{f_0'}{f_0}\ge(\nu+1)\frac{f_1'}{f_1}
\]
by \eqref{eq:cap-compare}, and since $\nu+1>m-1$ this gives
\[
 \Ric_{\theta\theta}=\frac{h'}h\left(-\frac{h''}{h'} -(m-1)\frac{f_1'}{f_1}\right)\ge0,
\]
where $h'=0$ we have $\Ric_{\theta\theta}=0$. Furthermore $\Ric_{tt}\ge m-1>0$, and $\Ric_{\omega\omega}>0$ as in \eqref{eq:sphere-margin}, because on $[t_1,T]$ the functions $h'/h$ and $f_1'/f_1$ are bounded above by their values at $t_1$, where $(h,f_1)$ agrees with $(h_0,f_0)$ to first order.

\emph{Step 4: the choice of $\delta$.} The metric \eqref{eq:cap-metric} with the functions $(h,f)$ on $[0,T]$ is smooth and has $\Ric\ge0$, moreover $\Ric>0$ for $t<t_1$. On $[t_1+\frac23(T-t_1),T]$, we have $h=h(T)$ and $f(t)=\sin(\psi+t-t_1)=\sin(a-T+t)$. These are the properties (a) and (b) for $\kappa=1$ and the radius of $\mathbb S^1$ is $\eps=h(T)$. If the cut off function $\chi$ is chosen as a fixed function of $(t-t_1)/(T-t_1)$, then $h(T)$ depends continuously on $\delta$. It does not depend on the smoothing in Step~2. By \eqref{eq:cap-radius}, $h(T)\to0$ as $\delta\to0$, and $h(T)\ge c_ma^{m/(m-2)}$ for the largest admissible $\delta$. By the intermediate value theorem every $\eps\in(0,c_ma^{m/(m-2)}]$ is equal to $h(T)$ for some admissible $\delta$. This gives \eqref{eq:threshold}. %Scaling back by $\kappa^{-1/2}$ turns this condition into \eqref{eq:threshold}.

\emph{Step 5: the remaining properties.} By construction $f$ is increasing with $f(0)>0$ and $f'\le2$, and $h$ is nondecreasing with $h(0)=0$ and $h(T)=\eps$. Integrating \eqref{eq:f_0} gives $t_1\le C_m\sin\psi$, hence $T=t_1+a-\psi\le C_ma$. Since $f\le\sin a\le a$ and $h\le\eps$, we estimate the volume as follows.
\[
 \Vol(g_{\mathrm{cap}})=2\pi\Vol(\mathbb{S}^{m-1})\int_0^Th\,f^{m-1}\,dt\le C_m\,\eps\,a^m.
\]
This proves (c). For (d), let $\rho(t)=\arcsin(f(t))$. Near the boundary, $t$ is close to $T$, so $\rho(t)=a-T+t$ by (b), so this is the projection onto $B_\kappa^m(a)$. The image does not contain the center as $\rho(0)>0$. The map \eqref{eq:projection} sends the sphere $\{t\}\times\{\theta\} \times \mathbb{S}^{m-1}$ of radius $f(t)$ isometrically onto the sphere of radius $\rho(t)$ about the center of $B^m_\kappa(a)$, which also has intrinsic radius $f(t)$, and
\[
 \rho'(t)=\frac{f'(t)}{\sqrt{1-\kappa f(t)^2}}\le\frac2{\cos\frac14}\le3 .
\]
Hence the map is $3$-Lipschitz. A point $(\rho,\omega)$ of the image determines $t$ and $\omega$, so its preimage is a circle of length $2\pi h(t)\le2\pi\eps$, or one point if $t=0$.
\end{proof}

\subsection{Surgery over a decomposition into star-shaped cells}
Let $(B^m,g_B)$, $m\ge3$, be a complete Riemannian manifold and let $c_m,C_m$ be the constants of Lemma~\ref{lem:cap}. A \emph{decomposition of $B$ into star-shaped cells with round balls} consists of points $p_i\in B$, compact sets $\mathcal{C}_i\subset B$ called the \emph{cells}, numbers $a_i,\kappa_i>0$ and maps $E_i$, $i\in \mathbb{N}$, with the following properties.
\begin{enumerate}[label=\textup{(D\arabic*)}]
\item\label{D1} For every $i$ there is a continuous function $\rho_i$ from the unit sphere $U_i\subset T_{p_i}B$ to $(a_i,\infty)$ such that $E_i$ is a homeomorphism from $\{s\omega:\omega\in U_i,\ 0\le s\le\rho_i(\omega)\}$ onto $\mathcal{C}_i$ with $E_i(s\omega)=\exp_{p_i}(s\omega)$ for $s\le a_i$, and the curves $s\mapsto E_i(s\omega)$ are $1$-Lipschitz. We put $\partial \mathcal{C}_i=\{E_i(\rho_i(\omega)\omega):\omega\in U_i\}$ and $\rho_i^+=\max\rho_i$.
\item\label{D2} The cells cover $B$, the family $\{\mathcal{C}_i\}$ is locally finite, and $\mathcal{C}_i\cap \mathcal{C}_j\subset\partial \mathcal{C}_i\cap\partial \mathcal{C}_j$ for $i\ne j$.
\item\label{D3} $B(p_i,3a_i)$ is contained in $\mathcal{C}_i\setminus\partial \mathcal{C}_i$ and is isometric to $B^m_{\kappa_i}(3a_i)$, and $a_i\sqrt{\kappa_i}\le\frac14$.
\end{enumerate}
By \ref{D1} every point of $\mathcal{C}_i\setminus\{p_i\}$ can be written uniquely as $E_i(s\omega)$. We call $(s,\omega)$ its polar coordinates in $\mathcal{C}_i$. In the simplest case $E_i=\exp_{p_i}$, and the cells are star-shaped with respect to the geodesics from $p_i$. In Section~\ref{sec:noncompact} the curves $s\mapsto E_i(s\omega)$ are geodesics only inside the round ball. The union
\[
 \Sigma=\bigcup_i\partial \mathcal{C}_i
\]
is a closed subset of $B$. By \ref{D2} and \ref{D3} the balls $B(p_i,3a_i)$ are pairwise disjoint.

\begin{proposition} \label{prop:surgery}
Let $(B^m,g_B)$, $m\ge3$, be a complete Riemannian manifold with a decomposition into star-shaped cells with round balls, and let
\begin{equation}\label{eq:eps-all}
 0<\eps\le\inf_i\,c_m\left(\kappa_ia_i^m\right)^{1/(m-2)} .
\end{equation}
Let $(X,g_X)$ be obtained from $\mathbb{S}^1(\eps)\times B$ by replacing the set $\mathbb{S}^1(\eps)\times B(p_i,a_i)$ by the cap of Lemma~\ref{lem:cap} with parameters $(\kappa_i,a_i,\eps)$ for every $i$. Denote this cap by $Y_i\subset X$, and let $X_0=\mathbb{S}^1(\eps)\times\left(B\setminus\bigcup_iB(p_i,a_i)\right)$ be the part of $X$ that is not changed. Then the following holds.
\begin{enumerate}[label=\textup{(\alph*)}]
\item The Riemannian metric $g_X$ is a smooth complete Riemannian metric, equal to the product metric on $X_0$. If $\Ric_{g_B}\ge0$, then $\Ric_{g_X}\ge0$. The rotation of the circle factor of $X_0$ extends to an isometric action of $\mathbb{S}^1$ on $X$.
\item $\Vol(Y_i)\le C_m\,\eps\,a_i^m$, and every point of $Y_i$ can be joined to $\partial Y_i$ by a curve in $Y_i$ of length at most $C_ma_i$.
\item There is a continuous proper map $\Pi:X\to B$ which is the projection to the second factor on $X_0$ and maps $Y_i$ into $\overline B(p_i,a_i)\setminus\{p_i\}$. It is $C_m$-Lipschitz, and its fibers are the orbits of the circle action, either circles of length at most $2\pi\eps$, or single points.
\item There is a continuous map $\Psi:X\to\Sigma$ with $\Psi(\theta,y)=y$ for $y\in\Sigma$ and $\theta\in \mathbb{S}^1$, and with the following property. Let $y\in\Sigma$, $\theta_0\in \mathbb{S}^1$ and $x\in\Psi^{-1}(y)$, and let $i$ be an index such that $\Pi(x)\in \mathcal{C}_i$. Then $x$ can be joined to $(\theta_0,y)$ by a curve in $\Psi^{-1}(y)\cap\Pi^{-1}(\mathcal{C}_i)$ of length at most $\rho_i^++C_ma_i+\pi\eps$.
\item For $x,x'\in X_0$,
\[
\dist_X(x,x')\le\frac\pi2\,\dist_B(\Pi(x),\Pi(x'))+\pi\eps.
\]
\end{enumerate}
\end{proposition}

\begin{proof}
(a), (b) and (c). By \ref{D3} the product $\mathbb{S}^1(\eps)\times B$ contains the disjoint sets $\mathbb{S}^1(\eps)\times B(p_i,3a_i)$, which are isometric to $\mathbb{S}^1(\eps)\times B^m_{\kappa_i}(3a_i)$. By \eqref{eq:eps-all} and \ref{D3}, by applying Lemma~\ref{lem:cap} to each cap, and by Lemma~\ref{lem:cap}(b), the surgery gives a smooth Riemannian manifold. The nonnegativity of Ricci curvature follows from Lemma~\ref{lem:cap}(a), and the rotations of the coordinate $\theta$ of the caps \eqref{eq:cap-metric} extend the circle action. Claim (b) follows from Lemma~\ref{lem:cap}(c), and the required curve can be chosen as $\tau\mapsto(\tau,\theta,\omega)$, $t\le\tau\le T$.

Define $\Pi$ on $Y_i$ as the map \eqref{eq:projection}, written in polar coordinates about $p_i$. By Lemma~\ref{lem:cap}(d), it agrees with the projection near $\partial Y_i$, so $\Pi$ is continuous. Its fibers are as stated, and it is $C_m$-Lipschitz. If $A\subset B$ is compact, then $\Pi^{-1}(A)$ is a closed subset of the union of $\mathbb{S}^1\times\left(A\setminus\bigcup_iB(p_i,a_i)\right)$ with the caps $Y_i$ for which $\overline B(p_i,a_i)$ intersects $A$. By \ref{D2} there are finitely many such caps, so $\Pi^{-1}(A)$ is compact and $\Pi$ is proper. Since $\Pi$ is also Lipschitz and $B$ is complete, $g_X$ is complete. %A closed bounded subset of $X$ is mapped by the Lipschitz map $\Pi$ into a bounded, hence relatively compact, subset of the complete manifold $B$, and is therefore compact. Thus $g_X$ is complete.

(d) Let $x\in\Pi^{-1}(\mathcal{C}_i)$. By (c) we have $\Pi(x)\ne p_i$. Let $(s,\omega)$ be the polar coordinates of $\Pi(x)$ in $\mathcal{C}_i$, and put
\[
 \Psi(x)=E_i(\rho_i(\omega)\,\omega).
\]
This is a continuous function of $x\in\Pi^{-1}(\mathcal{C}_i)$ by \ref{D1}. If $\Pi(x)\in \mathcal{C}_i\cap \mathcal{C}_j$, then $\Pi(x)\in\partial \mathcal{C}_i\cap\partial \mathcal{C}_j$ by \ref{D2}, and both definitions give $\Psi(x)=\Pi(x)$. Since the closed sets $\Pi^{-1}(\mathcal{C}_i)$ form a locally finite cover of $X$, the map $\Psi$ is well defined and continuous, and $\Psi(\theta,y)=y$ for $y\in\Sigma$.

Now let $x\in\Psi^{-1}(y)$ and $\Pi(x)\in \mathcal{C}_i$, with polar coordinates $(s,\omega)$. Thus $y=E_i(\rho_i(\omega)\omega)$. On the cap $Y_i$, in the coordinates of \eqref{eq:cap-metric}, we have $\Psi(t,\theta,\omega)=E_i(\rho_i(\omega)\omega)$, because $\Pi$ preserves $\omega$ and $E_i=\exp_{p_i}$ on the ball of radius $a_i$. Hence, if $x=(t,\theta,\omega)\in Y_i$, the curve $\tau\mapsto(\tau,\theta,\omega)$, $t\le\tau\le T$, lies in $\Psi^{-1}(y)$. It has length at most $C_ma_i$ and ends at the point $(\theta,\exp_{p_i}(a_i\omega))$ of $X_0$. If $x=(\theta,E_i(s\omega))\in X_0$, the curve $\sigma\mapsto(\theta,E_i(\sigma\omega))$, $s\le\sigma\le\rho_i(\omega)$, lies in $\Psi^{-1}(y)$. It has length at most $\rho_i^+$ by \ref{D1} and ends at $(\theta,y)$. Finally the circle $\mathbb{S}^1\times\{y\}\subset X_0$ lies in $\Psi^{-1}(y)$. Then $(\theta,y)$, $(\theta_0,y)$ can be joined by a curve of length at most $\pi\eps$.

(e) Let $\gamma$ be a minimizing geodesic of $B$ from $\Pi(x)$ to $\Pi(x')$. Suppose that $\gamma$ meets $\overline B(p_i,a_i)$, and let $u$ and $u'$ be the first and the last point of $\gamma$ in this closed ball. A curve from $u$ to $u'$ that leaves $B(p_i,3a_i)$ has length at least $4a_i>\dist_B(u,u')$. Hence the part of $\gamma$ between $u$ and $u'$ stays in $B(p_i,3a_i)$, which by \ref{D3} is a convex ball in a round sphere, and it is the geodesic of this round ball from $u$ to $u'$. In particular it lies in $\overline B(p_i,a_i)$, and its length is the distance $d$ of $u$ and $u'$ in the round sphere. If $\phi\in[0,\pi]$ is the angle at $p_i$ between $u$ and $u'$, then $\sin(\sqrt{\kappa_i}\,d/2)=\sin(\sqrt{\kappa_i}\,a_i)\sin(\phi/2)$, and the shortest curve from $u$ to $u'$ in the sphere
$\partial B(p_i,a_i)$ has length
\[
 \kappa_i^{-1/2}\sin(\sqrt{\kappa_i}\,a_i)\,\phi  \le\pi\,\kappa_i^{-1/2}\sin(\sqrt{\kappa_i}\,a_i)\sin(\phi/2)\le\frac\pi2\,d .
\]
Replacing the part of $\gamma$ inside the ball by such a curve for every ball met by $\gamma$, we obtain a curve from $\Pi(x)$ to $\Pi(x')$ in $B\setminus\bigcup_iB(p_i,a_i)$ of length at most $\frac\pi2\dist_B(\Pi(x),\Pi(x'))$. Its lift to $X_0$ with constant $\mathbb{S}^1$ coordinate, followed by a curve in the $\mathbb{S}^1$ over $\Pi(x')$, joins $x$ to $x'$.
\end{proof}

\subsection{Closed manifolds with large volume and small widths}\label{sec:closed-volume}

We apply Proposition~\ref{prop:surgery} to the round sphere $\mathbb{S}^m(R)$, $m=n-1$, divided into Voronoi cells of size $1$. The resulting closed $n$-manifolds $X_R$ are the desired counterexamples for the inequality (U) of \eqref{eq:UL} in every dimension $n\ge4$. 

\begin{proof}[Proof of Theorem~\ref{thm:closed-examples}(ii)]
Fix $n\ge4$ and put $m=n-1\ge3$. Let $\mathbb{S}^m(R)$ be the round sphere of radius $R$, with $R$ large.

{\bf The cells.} Let $\{p_i\}_{i=1}^{N_R}$ be a maximal $1$-separated subset of $\mathbb{S}^m(R)$ and let
\[
 \mathcal{C}_i=\{x\in \mathbb{S}^m(R):\dist(x,p_i)\le \dist(x,p_j),\, \forall j\}
\]
be its Voronoi cells. Then
\begin{equation}\label{eq:voronoi-round}
 B(p_i,\tfrac12)\subset \mathcal{C}_i\subset\overline B(p_i,1),
\end{equation}
and the number of cells satisfies $N_R\le C_mR^m$, because the balls $B(p_i,\frac12)$ are disjoint. View $\mathbb{S}^m(R)$ as a subset of $\R^{m+1}$. The condition $\dist(x,p_i)\le \dist(x,p_j)$ is the linear inequality $\langle x,p_i-p_j\rangle\ge0$, so $\mathcal{C}_i$ is the intersection of $\mathbb{S}^m(R)$ with a convex polyhedral cone, and it lies in the open hemisphere centered at $p_i$. The central projection of this hemisphere onto the tangent hyperplane at $p_i$ maps great circles through $p_i$ to lines through the origin and maps $\mathcal{C}_i$ onto a compact convex polyhedron containing a neighborhood of the origin. Hence \ref{D1} holds with $E_i=\exp_{p_i}$ and $\frac12\le\rho_i\le1$. A point of $\mathcal{C}_i\cap \mathcal{C}_j$, $i\ne j$, lies on the hyperplane $\langle x,p_i-p_j\rangle=0$ and hence on the boundary of both polyhedra. Together with the obvious covering and finiteness properties this proves \ref{D2}. The union $\Sigma=\bigcup_i\partial \mathcal{C}_i$ is a finite polyhedron of dimension $m-1$.

Fix $a\in(0,\frac18)$ so that $\Vol B(p_i,a)\le\frac12\Vol B(p_i,\frac12)$ for all large $R$. Put $a_i=a$ and $\kappa_i=R^{-2}$. Then \ref{D3} holds for large $R$. Let
\[
 \eps_R=c_m\,a^{m/(m-2)}R^{-2/(m-2)},
\]
so that \eqref{eq:eps-all} holds with equality. Let $(X_R,\bar g_R)$ be the closed manifold given by Proposition~\ref{prop:surgery}. It has $\Ric\ge0$.

{\bf Volume and diameter.} The set $X_0$ has volume $2\pi\eps_R\Vol\left(\mathbb{S}^m(R)\setminus\bigcup_iB(p_i,a)\right)$, which is at least $\pi\eps_R\Vol \mathbb{S}^m(R)$ by the choice of $a$ and \eqref{eq:voronoi-round}. By Proposition~\ref{prop:surgery}(b) and \eqref{eq:voronoi-round} the caps have total volume at most $C_mR^m\eps_R$. Hence
\begin{equation}\label{eq:XR-volume}
 c_m\,\eps_RR^m\le\Vol X_R\le C_m\,\eps_RR^m .
\end{equation}
By Proposition~\ref{prop:surgery}(b) every point of $X_R$ is within distance $C_ma$ of $X_0$, and by Proposition~\ref{prop:surgery}(e) any two points of $X_0$ have distance at most $\frac\pi2\cdot\pi R+\pi\eps_R$. Hence $\diam X_R\le C_mR$.

{\bf Widths.} By Proposition~\ref{prop:surgery}(d) the fibers of $\Psi:X_R\to\Sigma$ have diameter at most $2(1+C_ma+\pi\eps_R)\le C_m$. Since $\dim\Sigma=m-1=n-2$, we have
\begin{equation}\label{eq:XR-w1}
 \UW_{n-2}(X_R)\le C_m.
\end{equation}
By Proposition~\ref{prop:surgery}(c) the fibers of $\Pi:X_R\to \mathbb{S}^m(R)$ have diameter at most $\pi\eps_R$. Obviously, $\mathbb{S}^m(R)$ is a polyhedron of dimension $m=n-1$, so we have
\begin{equation}\label{eq:XR-w2}
 \UW_{n-1}(X_R)\le\pi\eps_R .
\end{equation}
The remaining $n-2$ widths $\UW_0,\dots,\UW_{n-3}$ are at most $\UW_0(X_R)=\diam X_R\le C_mR$. Therefore
\[
 P(X_R)\le C_m\,\eps_RR^{m-1},\quad
 \frac{\Vol X_R}{P(X_R)}\ge c_mR\longrightarrow\infty .
\]
For $n=4$ we have $m=3$ and $\eps_R=c_3a^3R^{-2}$, so that $\Vol X_R\asymp R$, $\UW_2(X_R)\le C$ and $\UW_3(X_R)\le CR^{-2}$.

{\bf Positive Ricci curvature.} We have seen that $\Ric_{\bar g_R}\ge0$, and $\Ric_{\bar g_R}>0$ on an open subset of each cap by Lemma~\ref{lem:cap}(a). By \cite{MRS}*{Theorem~A.2}, we can deform $\bar g_R$ to a metric $g_R$ such that  $\Ric_{g_R}>0$ and $\frac14\bar g_R\le g_R\le4\bar g_R$. By \ref{W3}, the widths differ only by factors of at most $2$, and the volume and the diameter change only by a constant factor. So all the estimates above hold for $g_R$ with different constants.
\end{proof}

\section{A noncompact manifold with faster volume growth}\label{sec:noncompact}

In this section we prove Theorem~\ref{thm:noncompact-example}. The main step is the case $n=k+2$, which is the smallest possible dimension by Proposition~\ref{prop:codim1}.

\begin{theorem}\label{thm:base-example}
For every integer $k\ge10$ there exists a complete Riemannian manifold $(X_k,G)$ of dimension $k+2$ with a base point $o\in X_k$ such that
\begin{equation}\label{eq:main-example}
 \Ric_G\ge0,\quad \UW_k(X_k,G)<\infty,\quad \Vol_GB_G(o,R)\asymp R^{k+\delta_k},\quad \forall R\ge1,
\end{equation}
where $\delta_k=(k^2-12k+24)/(k^2-6k+12)\in(0,1)$. More precisely, there is a proper continuous map $\Psi$ from $X_k$ to a locally finite polyhedron of dimension at most $k$ and a constant $C$ such that the diameter of its fibers is bounded above by $C$.
\end{theorem}

\begin{remark}
The scalar curvature of $G$ is positive and $\inf\Sc_G=0$. Meanwhile, $\Vol_G B_G(x,1)\to0$ as $x\to\infty$. The interested readers can verify them by direct computations. The volume collapsing is expected by Theorem~\ref{thm:nc}.
\end{remark}

The minimum $k=10$ gives a manifold of dimension $12$ and volume growth of order $R^{10+ 1/13}$. Throughout this section we fix some parameters as follows.
\begin{equation}\label{eq:parameters}
 m=k-2\ge8,\quad \alpha=\frac3{(m-1)(m+2)},\quad  s=(m-2)\alpha,\quad \beta=\frac{m-1}3,\quad
 \sigma=\frac12\left(\frac2m+s\right).
\end{equation}
These parameters are chosen so that
\begin{equation}\label{eq:parameter-margin}
 \frac2m<\sigma<s<1 , \quad\text{as}\quad s-\frac2m=\frac{m^2-8m+4}{m(m-1)(m+2)}>0\quad\text{for }m\ge8 .
\end{equation}
The construction has two parts. In Sections~\ref{sec:base}--\ref{sec:seed} we apply the circle surgery of Proposition~\ref{prop:surgery} to a noncompact base of dimension $m$ with cells of size $r^\sigma$ and obtain a complete manifold $(M_0^{m+1},g_0)$ with $\Ric\ge0$. The condition $\sigma>2/m$ makes it possible to adjust the circle radius to be the same for all cells. In Sections~\ref{sec:green}--\ref{sec:conclusion} we change $g_0$ conformally by a potential coming from the Green function that decays like $r^{-2s}$ and add a warped $\mathbb{S}^3$ factor. The condition $\sigma<s$ makes the width finite, and $s>2/m$ makes the volume grow faster than $R^k$. Constants in this section may depend on $m$ and on the choices made in the construction, but not on the radius $R$.

\subsection{The base}\label{sec:base}

The base of the surgery is a convex hypersurface (a graph of a convex function) in $\R^{m+1}$. Such a choice make it easy to prove that the boundary of cells in the next step form a polyhedron. On $\R^m$ let $r=|y|$, and put
\begin{equation}\label{eq:base-function}
 \zeta(r)=\frac1{4\,(e+r^2)^{1/2}\log^2(e+r^2)},\quad F(y)=f(|y|)\quad\text{with}\quad f(0)=0,\ \ f'(r)=\int_0^r\zeta(t)\,dt .
\end{equation}
The function $\zeta$ is smooth, positive, even and nonincreasing on $[0,\infty)$. Hence $f$ is a smooth even function and $F$ is smooth. Moreover when $t\ge1$ the elementary inequality $(e+t^2)^{1/2}\le2t$ holds. It follows that
$$\zeta(t)\le\frac t{2(e+t^2)\log^2(e+t^2)}=-\frac14\,\frac d{dt}\frac1{\log(e+t^2)},\quad
\int_1^\infty \zeta(t)\,dt\le\frac14.$$
Thus $|\nabla F|=f'\le \zeta(0)+\frac14<\frac12$. The Hessian of $F$ has the eigenvalue $f''=\zeta$ in the radial direction and the eigenvalue $f'/r$, the mean value of $\zeta$ on $[0,r]$, in the orthogonal directions. Since $\zeta$ is nonincreasing, $\zeta(r)\le f'(r)/r\le\min\{\zeta(0),1/(2r)\}\le1/(1+r)$. Hence $F$ is convex, and all eigenvalues of its Hessian satisfy
\begin{equation}\label{eq:base-hessian}
 \zeta(r)\le\Hess F\le\frac1{1+r} .
\end{equation}
The logarithmic factor in $\zeta$ reflects the fact that $f'$ is bounded, so that $f''$ is integrable. Let
\[
 g_B=dy^2+dF\otimes dF
\]
be the metric on $\R^m$ induced from the graph of $F$ in $\R^{m+1}$. Then $dy^2\le g_B\le2\,dy^2$, so $g_B$ is complete and uniformly bilipschitz to the Euclidean metric. In the coordinates $y$ the second fundamental form of the graph is $(1+|\nabla F|^2)^{-1/2}\Hess F$. By the Gauss equation and \eqref{eq:base-hessian}, the metric $g_B$ has nonnegative sectional curvature.

\subsection{The cells}\label{sec:cells}

For $y\in\R^m$ let $D(y,\varrho)$ be the Euclidean ball of radius $\varrho$ about $y$. Let $\ell_0>0$ be a small constant, to be fixed in the course of the construction, and let
\[
 \ell(r)=\ell_0\,(1+r)^{\sigma} .
\]
Write $r_i=|p_i|$ and $\ell_i=\ell(r_i)$. Let $\{p_i\}$ be a maximal subset of $\R^m$ such that
\[
 |p_i-p_j|\ge\min\{\ell_i,\ell_j\},\ i\ne j,
\]
It is locally finite because $\ell\ge\ell_0$. Let
\[
 \mathcal{C}_i=\{y\in\R^m:|y-p_i|\le|y-p_j|\text{ for all }j\}
\]
be the Voronoi cells of $\{p_i\}$ with respect to the Euclidean distance. They cover $\R^m$, and
\begin{equation}\label{eq:cell-bounds}
 D(p_i,\tfrac14\ell_i)\subset \mathcal{C}_i\subset D(p_i,2\ell_i).
\end{equation}
Indeed, the function $y\mapsto\ell(|y|)$ is $\ell_0$-Lipschitz, and we may assume $\ell_0\le\frac12$. If $y\in\mathcal{C}_i$ is not one of the $p_j$'s, then by maximality there is $p_j$ with $|y-p_j|<\ell(|y|)$, in turn $|y-p_i|<\ell(|y|)\le\ell_i+\frac12|y-p_i|$ and $|y-p_i|<2\ell_i$. This shows $\mathcal{C}_i\subset D(p_i,2\ell_i)$. To prove $D(p_i,\tfrac14\ell_i)\subset \mathcal{C}_i$, it suffices to notice that $|p_i-p_j|\ge\frac12\ell_i$ for $j\ne i$, and use the triangle inequality. If $|p_i-p_j|<\frac12\ell_i$, then $\ell_j>\frac12\ell_i$ and $|p_i-p_j|<\min\{\ell_i,\ell_j\}$, a contradiction. Consequently, each $\mathcal{C}_i$ is a compact convex polyhedron with $p_i$ in its interior. %The family $\{\mathcal{C}_i\}$ is locally finite, and $\mathcal{C}_i\cap \mathcal{C}_j\subset\partial \mathcal{C}_i\cap\partial \mathcal{C}_j$ for $i\ne j$. 
Similarly as in the closed case, the union
\[
 \Sigma=\bigcup_i\partial \mathcal{C}_i
\]
of the boundaries of the cells forms a locally finite simplicial complex of dimension $m-1$.

Since $\ell_i\le\ell_0(1+r_i)$, for small $\ell_0$ the two bounds in \eqref{eq:base-hessian} change at most by a factor $2$ on $\mathcal{C}_i$. Hence
\begin{equation}\label{eq:cell-hessian}
 \tfrac12\zeta(r_i)\le\Hess F\le\frac2{1+r_i}\quad\text{on }\mathcal{C}_i .
\end{equation}

\subsection{Replacing by round balls}\label{sec:round}

The surgery of Lemma~\ref{lem:cap} requires a ball of constant curvature. We produce such a ball in each cell by replacing a small cap of the graph with a spherical cap, i.e. a ball of constant curvature, that is less curved than the graph, and smoothing the edge. For the smoothing, fix a smooth even convex function $\vartheta:\R\to\R$ with $\vartheta(t)=|t|$ for $|t|\ge1$. For $\delta>0$ and two functions $w_1,w_2$ let
\[
 \max\nolimits_\delta(w_1,w_2)=\tfrac12(w_1+w_2)+\tfrac12\delta\,\vartheta\left(\frac{w_1-w_2}\delta\right).
\]
This function is equal to $\max\{w_1,w_2\}$ where $|w_1-w_2|\ge\delta$. If $w_1$ and $w_2$ are smooth convex functions on a convex open subset of $\R^m$, then $\max_\delta(w_1,w_2)$ is smooth and convex, and its gradient at each point is a convex combination of $\nabla w_1$ and $\nabla w_2$, because $|\vartheta'|\le1$ and $\vartheta''\ge0$.

The following lemma is the replacement step. 

\begin{lemma}\label{lem:round}
Let $w$ be a smooth function on a ball $D(p,\varrho)\subset\R^m$ with $|\nabla w|\le\frac12$ such that all eigenvalues of $\Hess w$ lie in $[\mu,\nu]$, where $0<\mu\le\nu$ and $\mu\varrho\le\tfrac12$. Then there is a smooth convex function $\tilde w$ on $D(p,\varrho)$ with $|\nabla\tilde w|\le1$ which coincides with $w$ near the boundary of the ball, and whose graph over the smaller ball $D(p,\frac14\varrho\,(\mu/\nu)^{1/2})$ is contained in a round sphere of radius $4/\mu$ in $\R^{m+1}$.
\end{lemma}

\begin{proof}
The statement is invariant under scaling of $\R^{m+1}$, under translations of $\R^m$ and under addition of constants to $w$. By scaling we may assume $\mu=4$, so that $\varrho\le\frac18$. Let
\[
 \psi(y)=-\sqrt{1-|y|^2}
\]
be the function whose graph is the lower unit hemisphere. By direct computation, the eigenvalues of $\Hess \psi$ are $(1-|y|^2)^{-1/2}$ and $(1-|y|^2)^{-3/2}$. After a translation and possibly adding a constant, we may assume that $\psi(p)=w(p) +\frac14\varrho^2$ and $\nabla w(p)=\nabla \psi(p)$. Then $|\nabla\psi(p)|=|\nabla w(p)|\le\frac12$, so $|p|\le1/\sqrt5$ and $|y|\le\frac35$ on $D(p,\varrho)$. Hence on this ball $|\nabla\psi|\le\frac34$ and the eigenvalues of $\Hess\psi$ lie in $[1,2]$, so those of $\Hess(w-\psi)$ lie in $[2,\nu]$. Therefore
\[
 -\tfrac14\varrho^2+|y-p|^2\le w(y)-\psi(y)\le-\tfrac14\varrho^2+\tfrac\nu2\,|y-p|^2 .
\]
It follows that $w-\psi\ge\frac18\varrho^2$ for $|y-p|\ge\frac34\varrho$, and that $\psi-w\ge\frac18\varrho^2$ for $|y-p|\le\frac12\varrho\,\nu^{-1/2}$. Hence the function $\tilde w=\max_\delta(w,\psi)$ with $\delta=\frac18\varrho^2$ coincides with $w$ in the first region and with $\psi$ in the second, and it has the required properties.
\end{proof}

We apply Lemma~\ref{lem:round} to the function $F$ on each of the balls $D(p_i,\frac14\ell_i)$, which lie in the interior of the cells by \eqref{eq:cell-bounds}, with $\mu=\frac12\zeta(r_i)$ and $\nu=2/(1+r_i)$ as in \eqref{eq:cell-hessian}. Note that $|\nabla F|<\frac12$ and $\zeta(r_i)\ell_i\le\ell_0$. We obtain a smooth convex function $\tilde F$ on $\R^m$ with $|\nabla\tilde F|\le1$ which coincides with $F$ outside these balls. Let
\[
 \tilde g_B=dy^2+d\tilde F\otimes d\tilde F
\]
be the metric induced from the graph of $\tilde F$. Then $dy^2\le\tilde g_B\le2\,dy^2$, so $\tilde g_B$ is complete and uniformly biLipschitz to the Euclidean metric. It has nonnegative sectional curvature because $\tilde F$ is convex, and it coincides with $g_B$ outside the balls $D(p_i,\frac14\ell_i)$. Let $3a_i$ be the radius of the smaller ball about $p_i$ in Lemma~\ref{lem:round}, over which the graph of $\tilde F$ is a piece of a round sphere, and let $\kappa_i$ be the curvature of this sphere. Then $a_i\asymp\ell_i\,((1+r_i)\zeta(r_i))^{1/2}$ and $\kappa_i\asymp \zeta(r_i)^2$, that is,
\begin{equation}\label{eq:seed-hole-radius}
 a_i\asymp\frac{r_i^{\sigma}}{\log r_i}, \quad
 \kappa_i\asymp\frac1{r_i^2\log^4r_i},\ \forall r_i\ge2 .
\end{equation}
Since $\tilde g_B\ge dy^2$, a curve of length less than $3a_i$ which starts at $p_i$ stays in $D(p_i,3a_i)$. Hence the ball of radius $3a_i$ about $p_i$ with respect to $\tilde g_B$ is a geodesic ball of this sphere, and it is isometric to the ball $B^m_{\kappa_i}(3a_i)$ of Section~\ref{sec:surgery}. From now on $B(p_i,\varrho)$ denotes a ball with respect to $\tilde g_B$.

\paragraph{\bf Polar coordinates in the cells.}
Let $\omega$ be a unit tangent vector at $p_i$ for $\tilde g_B$. For $0\le t\le a_i$ let $E_i(t\omega)=\exp_{p_i}(t\omega)$. The $E_i$'s are geodesics of the round ball $B(p_i,a_i)$. The boundary of this ball is a round sphere in an affine hyperplane of $\R^{m+1}$ which is parallel to the tangent plane of the graph at $p_i$. In the coordinates of $\R^m$ it is therefore an ellipsoid, and the closed ball is the convex body bounded by this ellipsoid, which contains $p_i$ in its interior. For $t\ge a_i$ we continue on the straight line of $\R^m$ through $p_i$ and the point $y_\omega=E_i(a_i\omega)$, and put
\[
 E_i(t\omega)=y_\omega+\frac{t-a_i}{\sqrt2}\,\frac{y_\omega-p_i}{|y_\omega-p_i|} \quad\text{for }a_i\le t\le\rho_i(\omega),
\]
where $\rho_i(\omega)$ is the value of $t$ at which this curve reaches the boundary of $\mathcal{C}_i$. A ray of $\R^m$ which starts at $p_i$ meets the ellipsoid exactly once and the boundary of the convex polyhedron $\mathcal{C}_i$ exactly once. Hence $\rho_i$ is continuous, and $E_i$ is a homeomorphism from $\{t\omega:0\le t\le\rho_i(\omega)\}$ onto $\mathcal{C}_i$. The curves $t\mapsto E_i(t\omega)$ are $1$-Lipschitz for $\tilde g_B$, because $\tilde g_B\le2\,dy^2$, and by \eqref{eq:cell-bounds}
\begin{equation}\label{eq:cell-radial}
 \tfrac14\ell_i\le\rho_i\le C\ell_i .
\end{equation}

\paragraph{\bf The decomposition.}
For small $\ell_0$ the cells $\mathcal{C}_i$, together with the maps $E_i$ and the numbers $a_i$ and $\kappa_i$, form a decomposition of $(\R^m,\tilde g_B)$ into star-shaped cells with round balls in the sense of Section~\ref{sec:surgery}. Indeed, \ref{D1} was just shown, and \ref{D2} holds because the family of cells is locally finite by \eqref{eq:cell-bounds}, and two cells meet only in the bisecting hyperplane of their centers. For \ref{D3} note that $B(p_i,3a_i)\subset D(p_i,\frac14\ell_i)$ lies in the interior of $\mathcal{C}_i$ and is round, and that $a_i\sqrt{\kappa_i}\le \zeta(r_i)\ell_i\le\ell_0\le\frac14$. Moreover, since $3a_i\le\frac14\ell_i$, $\mathcal{C}_i\supset D(p_i,\frac14\ell_i)$ and $\tilde g_B\le2\,dy^2$,
\begin{equation}\label{eq:hole-volume}
 \Vol_{\tilde g_B}B(p_i,a_i)\le\tfrac12\Vol_{\tilde g_B}(\mathcal{C}_i).
\end{equation}

\subsection{The manifold after surgery}
\label{sec:seed}

\begin{proposition}\label{prop:seed}
There are a complete Riemannian manifold $(M_0^{m+1},g_0)$ with $\Ric_{g_0}\ge0$ and an isometric action of $\mathbb{S}^1$, a point $p\in M_0$, and a proper continuous map $\Psi_0:M_0\to\Sigma$ to the polyhedron $\Sigma$ of Section~\ref{sec:cells}, which has dimension at most $m-1$, such that the following holds with $r(x)=\dist_{g_0}(p,x)$.
\begin{enumerate}[label=\textup{(\alph*)}]
\item $cR^m\le\Vol_{g_0}B_{g_0}(p,R)\le CR^m$ for $R\ge1$.
\item Every fiber $\Psi_0^{-1}(y)$ contains a point $x_y$ such that every $x\in\Psi_0^{-1}(y)$ can be joined to $x_y$ by a curve in $\Psi_0^{-1}(y)$ of length at most $C(1+r(x))^\sigma$, along which $c\,(1+r(x))\le1+r\le C(1+r(x))$.
\end{enumerate}
\end{proposition}

From now on $r$ denotes $r(x)=\dist_{g_0}(p,x)$ on $M_0$, and the radial coordinate of the base $\R^m$ is written $|y|$. The rest of this subsection is devoted to the proof of this proposition.

\paragraph{\bf The radius of the circle.}
The base of the surgery is $(\R^m,\tilde g_B)$, with the decomposition of Section~\ref{sec:round}. The key estimate is
\begin{equation}\label{eq:capacity}
 \kappa_ia_i^m\asymp\frac{r_i^{\,m\sigma-2}}{\log^{m+4}r_i}\longrightarrow\infty,\quad r_i\to\infty.
\end{equation}
It follows from \eqref{eq:seed-hole-radius} and $\sigma>2/m$. Since only finitely many points $p_i$ lie in any bounded set, it follows that
\[
 \inf_i\,c_m\left(\kappa_ia_i^m\right)^{1/(m-2)}>0 .
\]
Fix $\eps>0$ less than this infimum. Let $(M_0,g_0)$ be the manifold and $\Pi_0:M_0\to\R^m$, $\Psi_0:M_0\to\Sigma$ the maps given by Proposition~\ref{prop:surgery} for the base $(\R^m,\tilde g_B)$. Then $\Ric_{g_0}\ge0$, and $\mathbb{S}^1$ acts isometrically. We use the notation $X_0$ and $Y_i$ of Proposition~\ref{prop:surgery}. Fix $y_0\in\Sigma$ and $\theta_0\in \mathbb{S}^1$, and let $p=(\theta_0,y_0)\in X_0$.

\paragraph{\bf Distances.} We compare $r(x)$ with $|\Pi_0(x)|$.
By Proposition~\ref{prop:surgery}(c), $\Pi_0$ is Lipschitz, and $\tilde g_B$ is biLipschitz to the Euclidean metric. Hence
\begin{equation}\label{eq:seed-distance-lower}
 |\Pi_0(x)|\le C\,r(x)+C,\ \forall x\in M_0.
\end{equation}
Conversely, by Proposition~\ref{prop:surgery}(b) and (e), and since $a_i\le C(1+r_i)^\sigma$,
\begin{equation}\label{eq:seed-distance-upper}
 r(x)\le C\,|\Pi_0(x)|+C,\ \forall x\in M_0.
\end{equation}

\paragraph{\bf Volume.} We estimate the volume of $B_{g_0}(p,R)$. By \eqref{eq:seed-distance-lower}, $B_{g_0}(p,R)\subset\Pi_0^{-1}(D(0,CR))$ for $R\ge1$. The upper bound can be derived in two parts. For the part in $X_0$ we have
$$\Vol(B_{g_0}(p,R)\cap X_0)\le 2\pi\eps\Vol_{\tilde g_B}D(0,CR)\le CR^m.$$
On the other hand, the caps that intersect $B_{g_0}(p,R)$ all have centers with $r_i\le CR$, and the corresponding balls $B(p_i,a_i)$ are disjoint, contained in $D(0,C'R)$. By Proposition~\ref{prop:surgery}(b) the total volume of these caps is at most $C\eps\sum_ia_i^m\le CR^m$. This proves the upper bound in (a). 

For the volume lower bound, we use a larger ball $B_{g_0}(p,CR)$. Notice that the cells $\mathcal{C}_i$ with $r_i\le R/2$ cover $D(0,R/4)$ for large $R$, because $\ell(r)=o(r)$. The part of $\Pi_0^{-1}(\mathcal{C}_i)$ in $X_0$ has volume at least $\pi\eps\Vol_{\tilde g_B}(\mathcal{C}_i)$ by \eqref{eq:hole-volume}, and it lies in $B_{g_0}(p,CR)$ by \eqref{eq:seed-distance-upper}. Since the cells have disjoint interiors and $\tilde g_B\ge dy^2$, it follows that $\Vol_{g_0}B_{g_0}(p,CR)\ge c\,R^m$.

\paragraph{\bf The map $\Psi_0$.}
It is immediate to see that $\Psi_0$ is proper. Indeed, a compact subset of $\Sigma$ intersects finitely many cells, and its preimage is a closed subset of the preimage under the proper map $\Pi_0$ of the union of these cells. 

Let $y\in\Sigma$ and put $x_y=(\theta_0,y)$. By Proposition~\ref{prop:surgery}(d) every $x\in\Psi_0^{-1}(y)$ is joined to $x_y$ by a curve in $\Psi_0^{-1}(y)\cap\Pi_0^{-1}(\mathcal{C}_i)$ of length at most
\[
 \rho_i^++C_ma_i+\pi\eps\le C\ell_i\le C(1+r_i)^\sigma ,
\]
where $\Pi_0(x)\in \mathcal{C}_i$. For $y'\in \mathcal{C}_i$ we have $\left||y'|-r_i\right|\le C\ell_i\le\frac12(1+r_i)$ if $\ell_0$ is small.
Together with \eqref{eq:seed-distance-lower} and \eqref{eq:seed-distance-upper} this shows that $1+r$ is comparable to $1+r_i$ on $\Pi_0^{-1}(\mathcal{C}_i)$, which gives (b) and completes the proof of Proposition~\ref{prop:seed}. \qed

\subsection{A Green potential as conformal factor}\label{sec:green}

%From now on we use only the properties of $(M_0,g_0)$ stated in Proposition~\ref{prop:seed}, except in Section~\ref{sec:further}. 
By Proposition~\ref{prop:seed}(a) and $m>2$, it holds
\[
 \int_1^\infty\frac{t\,dt}{\Vol_{g_0}B_{g_0}(p,t)}<\infty.
\]
Then $(M_0,g_0)$ is nonparabolic hence has a minimal positive Green function $\mathcal G$, and by \cite{LiYau}*{Theorem~5.2}, 
\begin{equation}\label{eq:green-estimate}
 \mathcal G(x,y)\asymp\int_{\dist(x,y)}^\infty
 \frac{t\,dt}{\Vol_{g_0}B_{g_0}(y,t)} .
\end{equation}

Let $\chi_0\ge0$ be a smooth function with compact support on $M_0$ which is not identically zero and is invariant under the action of $\mathbb{S}^1$, and let
\begin{equation}\label{eq:potential}
 H(x)=\int_{M_0}\mathcal G(x,y)\,\chi_0(y)\,dV_{g_0}(y).
\end{equation}
Then $H$ is smooth, positive and $\mathbb{S}^1$-invariant, and
\[
 -\Delta H=\chi_0\ge0,
\]
so $H$ is superharmonic, and harmonic outside the support of $\chi_0$. For $y$ in the support of $\chi_0$ and $t\ge1$ the volume $\Vol B(y,t)$ is comparable to $t^m$ by Proposition~\ref{prop:seed}(a). Hence \eqref{eq:green-estimate} gives
\begin{equation}\label{eq:H-comparison}
 c\,(1+r(x))^{2-m}\le H(x)\le C(1+r(x))^{2-m} .
\end{equation}
The Cheng--Yau gradient estimate \cite{ChengYau} gives
\begin{equation}\label{eq:H-gradient}
 |\nabla\log H|(x)\le\frac C{r(x)}
\end{equation}
outside a compact set. 

\subsection{The conformal metric and its Ricci curvature}\label{sec:metricG}

Let $\alpha$, $\beta$ be as in \eqref{eq:parameters}, and $ u=\alpha\log H$. We use the metric 
\begin{equation}\label{eq:final-metric}
 G=e^{2u}g_0+\eta^2e^{-2\beta u}g_{\mathbb{S}^3}
\end{equation}
on $X_k=M_0\times \mathbb{S}^3$, where $\eta>0$ is a constant to be chosen. The manifold $X_k$ has dimension $m+4=k+2$.

\begin{lemma}\label{lem:ricci-G}
Let $V,W$ be unit tangent vectors of $M_0$ and let $E$ be a unit vector for $G$ tangent to $\mathbb{S}^3$. We can compute the Ricci curvature of $G$. First $\Ric_G(V,E)=0$. Then, with gradients, Hessians and Laplacians computed with respect to $g_0$, we have
\begin{align}
 \Ric_G(V,W)&=\Ric_{g_0}(V,W)-\frac1\alpha\,du(V)\,du(W) -(\Delta u)\,g_0(V,W),\label{eq:horizontal-ricci}\\
 \Ric_G(E,E)&=2\eta^{-2}e^{2\beta u}+\beta e^{-2u}\Delta u.\label{eq:vertical-ricci} 
\end{align}
\end{lemma}
The proof is mostly a straightforward computation.
\begin{proof}
Let $\hat g_0=e^{2u}g_0$ and $\varphi=\eta e^{-\beta u}$, so that $G=\hat g_0+\varphi^2g_{\mathbb{S}^3}$ is a warped product with fiber $\mathbb{S}^3$. Then the only possibly nonzero Ricci curvature terms are as follows.
\[
 \Ric_G(V,W)=\Ric_{\hat g_0}(V,W) -\frac3\varphi\Hess_{\hat g_0}\varphi(V,W),
 \quad
 \Ric_G(E,E)=\frac2{\varphi^2}-\frac{\Delta_{\hat g_0}\varphi}{\varphi}-2\,\frac{|\nabla\varphi|^2_{\hat g_0}}{\varphi^2}.
\]
 Under a conformal change Ricci curvature changes in the following way,
\[
 \Ric_{\hat g_0}=\Ric_{g_0}-(m-1)\Hess u+(m-1)\,du\otimes du -\left(\Delta u+(m-1)|\nabla u|^2\right)g_0.
\]
Meanwhile, a direct computation gives
\[
 \frac1\varphi\Hess_{\hat g_0}\varphi =-\beta\Hess u+(2\beta+\beta^2)\,du\otimes du-\beta|\nabla u|^2g_0 .
\]
By the choice $3\beta=m-1$, the $\Hess u$ and the terms with $|\nabla u|^2g_0$ cancel in $\Ric_G(V,W)$, and the coefficient of $du\otimes du$ in $\Ric_G(V,W)$ is
\[
 (m-1)-3(2\beta+\beta^2)=-3\beta(1+\beta) =-\frac{(m-1)(m+2)}3=-\frac1\alpha .
\]
The above computation proves \eqref{eq:horizontal-ricci}. Similarly,
\[
 \frac{\Delta_{\hat g_0}\varphi}{\varphi} =e^{-2u}\left(-\beta\Delta u+\beta^2|\nabla u|^2-(m-1)\beta|\nabla u|^2\right), \quad
 \frac{|\nabla\varphi|^2_{\hat g_0}}{\varphi^2}=e^{-2u}\beta^2|\nabla u|^2 ,
\]
and similarly the terms with $|\nabla u|^2$ cancel in $\Ric_G(E,E)$ because $3\beta^2=(m-1)\beta$. This gives \eqref{eq:vertical-ricci}.
\end{proof}

\begin{proposition}\label{prop:ricci-G}
For a suitable choice of $\eta$, $\Ric_G\ge0$ and $\Ric_G(E,E)>0$ for all vectors $E\ne0$ tangent to $\mathbb{S}^3$.
\end{proposition}

\begin{proof}
Inserting $u=\alpha\log H$ into \eqref{eq:horizontal-ricci} we get $du=\alpha\,d\log H$ and $\Delta u=\alpha\,(\Delta H/H-|\nabla\log H|^2)$ and
\begin{equation}\label{eq:horizontal-endpoint}
 \Ric_G|_{TM_0}=\Ric_{g_0}-\alpha\,\frac{\Delta H}H\,g_0 +\alpha\left(|\nabla\log H|^2g_0-d\log H\otimes d\log H\right)\ge0 .
\end{equation}
The first term is nonnegative by Proposition~\ref{prop:seed}, the second because $\Delta H\le0$, and the third by the Cauchy--Schwarz inequality.

For other directions consider the function
\[
 \mathcal Q=(-\Delta u)\,e^{-2(\beta+1)u}.
\]
It is bounded and continuous, as outside the support of $\chi_0$ we have $-\Delta u=\alpha|\nabla\log H|^2$, and \eqref{eq:H-comparison}, \eqref{eq:H-gradient} give
\begin{equation}\label{eq:vertical-decay}
 0\le\mathcal Q\le C\,r^{-2+2(\beta+1)s}=C\,r^{-2/(m-1)} ,
\end{equation}
because $(\beta+1)s=(m-2)/(m-1)$. Let $\mathcal Q_{\max}=\sup\mathcal Q$ and choose $\eta^2=(\beta(1+\mathcal Q_{\max}))^{-1}$. By \eqref{eq:vertical-ricci},
\[
 \Ric_G(E,E)=e^{2\beta u}\left(2\eta^{-2}-\beta\mathcal Q\right) \ge\beta\,(2+\mathcal Q_{\max})\,e^{2\beta u}>0 . \qedhere
\]
\end{proof}

\subsection{Width and volume growth bounds}
\label{sec:conclusion}

Fix $z_0\in \mathbb{S}^3$ and let $o=(p,z_0)$. By \eqref{eq:H-comparison},
\begin{equation}\label{eq:conformal-factor}
 c\,(1+r)^{-s}\le e^u\le C(1+r)^{-s}, \quad s=(m-2)\alpha .
\end{equation}
Let
\[
 \Phi(R)=\int_0^R(1+t)^{-s}\,dt ,
\]
so that $\Phi(R)\asymp R^{1-s}$ for $R\ge1$.

\paragraph{\bf Distance.}
We provide some distance estimates from the decay of warping functions which will be used for volume estimates. Let $(x,z)\in X_k$. Along a curve from $o$ to $(x,z)$ with projection $x(t)$ to $M_0$ the speed with respect to $G$ is at least $e^{u}|\dot x|_{g_0}\ge c\,(1+r)^{-s}|\tfrac d{dt}r(x(t))|$. Hence,
\begin{equation}\label{eq:new-distance-lower}
 \dist_G(o,(x,z))\ge c\,\Phi(r(x)).
\end{equation}
Conversely, consider a curve that travels first in the sphere over $p$ for distance at most its intrinsic diameter $D_0=\pi\eta e^{-\beta u(p)}$, and then along a minimizing geodesic of $g_0$ from $p$ to $x$ with constant sphere coordinate. Its length gives the distance upper bound
\begin{equation}\label{eq:new-distance-upper}
 \dist_G(o,(x,z))\le D_0+C\,\Phi(r(x)).
\end{equation}
Consequently
\begin{equation}\label{eq:product-ball}
 B_G(o,c\,\Phi(R))\subset B_{g_0}(p,R)\times \mathbb{S}^3 \subset B_G(o,D_0+C\,\Phi(R)).
\end{equation}
In particular $G$ is complete, because $\Phi(R)\to\infty$ as $R\to\infty$.

\paragraph{\bf Width.}
We derive the $k$-widths upper bound. Consider the map
\[
 \Psi=\Psi_0\times\mathrm{id}:M_0\times \mathbb{S}^3\longrightarrow \Sigma\times \mathbb{S}^3 .
\]
It maps the manifold to a locally finite polyhedron of dimension at most $(m-1)+3=k$, and $\Psi$ is proper. The fiber of $\Psi$ over a point $(y,z)$ is $\Psi_0^{-1}(y)\times\{z\}$. By Proposition~\ref{prop:seed}(b) every point $(x,z)$ in this fiber is joined to $(x_y,z)$ by a curve in the fiber whose $g_0$-length is at most $C(1+r(x))^\sigma$. By \eqref{eq:conformal-factor} its length with respect to $G$ is at most
\begin{equation}\label{eq:width-final}
 C(1+r(x))^{-s}(1+r(x))^{\sigma}=C(1+r(x))^{\sigma-s}\le C ,
\end{equation}
when $\sigma<s$. Hence the fiber has diameter at most $2C$, in turn, $\UW_k(X_k,G)\le2C<\infty$. In fact, the lengths of these curves tend to zero as $r(x)\to\infty$ because $\sigma<s$.

\paragraph{\bf Volume growth.} Now we estimate the volume.
The volume form of $G$ is
\begin{equation}\label{eq:volume-form}
 dV_G=\eta^3e^{(m+1)u-3\beta u}\,dV_{g_0}\,dV_{\mathbb{S}^3}  =\eta^3H^{2\alpha}\,dV_{g_0}\,dV_{\mathbb{S}^3} ,
\end{equation}
since $3\beta=m-1$. By \eqref{eq:conformal-factor} the density $H^{2\alpha}$ is comparable to $(1+r)^{-2s}$. Using Proposition~\ref{prop:seed}(a) on the ball $B_{g_0}(p,R)$ for the lower bound, and on the dyadic annuli $B_{g_0}(p,2^{-j}R)\setminus B_{g_0}(p,2^{-j-1}R)$ for the upper bound, together with $m-2s>0$, we get
\begin{equation}\label{eq:weighted-volume}
 \Vol_G(B_{g_0}(p,R)\times \mathbb{S}^3)\asymp R^{\,m-2s} \quad(R\ge1).
\end{equation}
By \eqref{eq:product-ball} and \eqref{eq:weighted-volume}, for large $\varrho$,
\[
 \Vol_GB_G(o,\varrho)\asymp\varrho^{(m-2s)/(1-s)} .
\]
Finally
\[
 \frac{m-2s}{1-s}=m+2+\frac{ms-2}{1-s}=m+2+\frac{m^2-8m+4}{m^2-2m+4}=k+\delta_k.
\]
Recall that $1-s=(m^2-2m+4)/(m-1)(m+2)$, \eqref{eq:parameter-margin} and $m=k-2$. This completes the proof of Theorem~\ref{thm:base-example}. \qed

\subsection{Proof of Theorem~\ref{thm:noncompact-example}}

Let $k\ge10$ and $n\ge k+2$. Let $(X_k,G)$ be the manifold of
Theorem~\ref{thm:base-example}, let $\mathbb{T}^{n-k-2}$ be a flat torus with $\mathbb T^0$ being one point, and let
\[
 M=X_k\times \mathbb{T}^{n-k-2}
\]
with the product metric. Let $\Psi$ be the map of Theorem~\ref{thm:base-example}. The composition of $\Psi$ with the projection $M\to X_k$ maps $M$ to a polyhedron of dimension at most $k$, and its fibers are the products of the fibers of $\Psi$ with the compact $\mathbb{T}^{n-k-2}$. Hence $\UW_k(M)<\infty$. Taking the product with a compact manifold does not change the volume growth order,  so the volume growth of $M$ at a fixed point is still of order $R^{k+\delta_k}$. \qed

\section{Volume bounds from widths}\label{sec:collapsed}
In this section we prove Proposition~\ref{prop:codim1}, Theorem~\ref{thm:linear}, Theorem~\ref{thm:dim3}, and then Theorem~\ref{thm:nc}. We write $w_j=\UW_j(M)$.

\subsection{Pulling back Cubes}\label{sec:limits}

A cube in a noncollapsed limit space can be pulled back to the manifolds of the sequence, and the distances between its opposite faces are almost preserved. By the cube lemma (Lemma~\ref{lem:cube}) this gives lower bounds for widths. They are used below in the form of Lemma~\ref{lem:local-width} for the codimension-one bound, and in the form of Lemma~\ref{lem:split-cube} for Theorem~\ref{thm:nc}.

We recall the facts about noncollapsed limits that are used below from \cites{CheegerColdingI,Colding}. Let $(M_i^n,g_i,p_i)$ be complete Riemannian manifolds with $\Ric_{g_i}\ge0$ and $\Vol B(p_i,1)\ge v_0>0$ which converge in the pointed Gromov--Hausdorff (pGH in short) topology to $(X,\dist,p)$. Then:
\begin{enumerate}[label=\textup{(N\arabic*)}]
\item\label{N1} If $x_i\in M_i$ converge to $x\in X$, then $\Vol B(x_i,r)\to\mathcal H^n(B_X(x,r))$ for every $r>0$, where $\mathcal H^n$ is the $n$-dimensional Hausdorff measure on $X$. Moreover, the Bishop--Gromov inequality holds for $(X,\dist,\mathcal H^n)$.
\item\label{N2} The set of \emph{regular points} $\mathcal{R}$, at which every tangent cone is isometric to $\R^n$, has full $\mathcal H^n$-measure and is therefore dense in $X$.
\item\label{N3}  A point $x\in X$ is regular, if and only if $\mathcal H^n(B_X(x,r))/\omega_nr^n\to1$ as $r\to0$.
\item\label{N4} If $K\subset X$ is a compact set of regular points, then for all large $i$ there are open sets $U_i\subset M_i$ and topological embeddings $f_i:U_i\to X$, in fact bi-H\"older, whose images contain $K$ and which are Gromov--Hausdorff approximations. This is \cite{KapovitchMondino}*{Remark~3.4}, which is a local version of the metric Reifenberg theorem \cite{CheegerColdingI}*{Appendix~1}.
\end{enumerate}

\begin{lemma}\label{lem:local-width} 
For every $n\ge2$ and $v>0$ there is a constant $c(n,v)>0$ with the following property. Let $(M^n,g)$ be a complete Riemannian manifold with $\Ric_g\ge0$, and let $p\in M$ and $r>0$ satisfy $\Vol B(p,r)\ge vr^n$. Then
\[
 \UW_{n-1}(\overline B(p,r/2),\dist_M)\ge c(n,v)\,r .
\]
In particular, $\UW_{n-1}(M)\ge c(n,v)\,r$.
\end{lemma}

\begin{proof}
By scaling we may assume $r=1$. Suppose that the lemma fails for some $n$ and $v$. Then there are complete pointed manifolds $(M_i,g_i,p_i)$ with $\Ric_{g_i}\ge0$, $\Vol B(p_i,1)\ge v$ and
\[
 w_i:=\UW_{n-1}(\overline B(p_i,1/2),\dist_{M_i})\longrightarrow0 .
\]
After passing to a subsequence, $(M_i,p_i)$ pGH converges to a noncollapsed limit $(X,\dist,p)$. By \ref{N2} there is a regular point $x\in B_X(p,1/8)$. Choose $x_i\in M_i$ converging to $x$. Since the tangent cone of $X$ at $x$ is $\R^n$, a diagonal argument gives that there exists a sequence of radii $\rho_i\to0$ such that
\begin{equation}\label{eq:blowup}
 (M_i,\rho_i^{-2}g_i,x_i)\longrightarrow(\R^n,0)
 \quad\text{and}\quad
 \frac{w_i}{\rho_i}\longrightarrow0 .
\end{equation}
This sequence is noncollapsed by the Bishop--Gromov inequality, and every point of its limit is regular. We apply \ref{N4} to it, with a cube $Q\subset\R^n$ of side length $1$ centered at the origin in the place of $K$, and pull back $Q$ by the embedding $f_i$. The result is a cube in $M_i$, that is, a continuous map $f_i^{-1}:Q\to M_i$. Since $f_i$ almost preserves distances, for large $i$ the images of opposite faces of $Q$ have distance at least $\frac12$ with respect to $\rho_i^{-2}g_i$, that is, at least $\rho_i/2$ in $M_i$, and the cube lies in $B(x_i,n\rho_i)\subset B(p_i,1/2)$. By Lemma~\ref{lem:cube}, applied to $\overline B(p_i,1/2)$ with the restriction of $\dist_{M_i}$, we get $w_i\ge\rho_i/2$, which contradicts \eqref{eq:blowup}. The last assertion follows from \ref{W2}.
\end{proof}

\begin{lemma}\label{lem:split-cube}
Let $(M_i^n,g_i,p_i)$ be complete Riemannian manifolds with $\Ric_{g_i}\ge0$ and $\Vol B(p_i,1)\ge v_0>0$. Suppose that they pGH converge to a metric product $X=\R^j\times Y$ with base point $p=(0,y_0)$, for some $1\le j\le n$. Then for every $L>0$ and every sufficiently large $i$ there is a continuous map
\[
 q_i:[0,L]^j\longrightarrow B(p_i,\sqrt j\,L+2)\subset M_i
\]
such that
\[
 \dist_{M_i}(q_i(F_a^-),q_i(F_a^+))\ge\frac L2,\ 1\le a\le j .
\]
In particular, $\UW_{j-1}(M_i)\to\infty$ as $i\to\infty$.
\end{lemma}

\begin{proof}
By \ref{N2} there is a regular point $(b,y)\in X$ with $\dist_Y(y,y_0)<1$. Translations along $\R^j$ are isometries of $X$. Hence every point of $\R^j\times\{y\}$ is regular. Fix $L>0$, let $Q=[0,L]^j$, and let $K=Q\times\{y\}\subset B_X(p,\sqrt j\,L+1)$. Let $f_i:U_i\to X$ be the embeddings given by \ref{N4} for this set $K$. Pulling back the cube $K$, we obtain the continuous map
\[
 q_i:Q\longrightarrow M_i,\quad q_i(w)=f_i^{-1}(w,y).
\]
Since $f_i$ almost preserves distances,
\[
 \dist_{M_i}(q_i(F_a^-),q_i(F_a^+))\ge\frac L2
 \quad\text{for }1\le a\le j
\]
for large $i$, and $q_i(Q)\subset B(p_i,\sqrt j\,L+2)$. By Lemma~\ref{lem:cube}, $\UW_{j-1}(M_i)\ge L/2$ for large $i$. Since $L$ is arbitrary, the last assertion follows.
\end{proof}

\begin{comment}
\begin{remark}
The cubes in Lemmas~\ref{lem:local-width} and~\ref{lem:split-cube} can also be obtained without \ref{N4}, from the Reifenberg property of \cite{CheegerColdingI}*{Appendix~1} alone. It implies that small balls of $M_i$ near the cube are contractible in the concentric balls of twice the radius, and a Gromov--Hausdorff approximation defined on the vertices of a fine triangulation of the cube can then be extended continuously over the skeleta as in \cite{Petersen}. Compare \cite{WangXieZhuZhu}*{proof of Theorem~1.6}.
\end{remark}
\end{comment}
\subsection{Volume bound via heat kernel pullback metric}

Let $(M^n,g)$ be a complete Riemannian manifold with $\Ric_g\ge0$, $P_{t}$ its heat semigroup. For $t>0$, $x\in M$ and $z\in T_xM$, consider the quadratic form
\begin{equation}\label{eq:heat-form}
 G_{t,x}(z,z)=\sup_{\psi\in C_c^\infty(M)}\left\{2\left\langle\nabla P_{t}\psi(x),z\right\rangle-P_{t}(|\nabla\psi|^2)(x)\right\} .
\end{equation}
It defines a symmetric tensor $G_t$, and $0\le G_t\le g$ when $\Ric_g\ge 0$. Put $D_t=g-G_t$, and let
\[
 0\le\lambda_1(t,x)\le\cdots\le\lambda_n(t,x)\le1,
 \quad
 \vartheta_j(t,x)=\sum_{a=1}^j\lambda_a(t,x),
\]
be the eigenvalues of $D_t$ at $x$ with respect to $g$ and their partial sums. We use two results of \cite{KongZhu} concerning $G_t$.

\noindent\textbf{(KZ1) Small eigenvalues give almost splitting.}
Let $(M_i,g_i,x_i)$ be complete pointed $n$-manifolds with $\Ric_{g_i}\ge0$ and let $1\le j\le n$. If $\vartheta_j(1,x_i)\to0$, then a subsequence pGH converges to a metric product $\R^j\times Y$ by \cite{KongZhu}*{Proposition~3.2}.

\noindent\textbf{(KZ2) Large eigenvalues give a volume bound.}
Let $1\le q<n$ and $\rho>0$, and suppose that at every point of $M$ at least $q$ eigenvalues of $D_t$ are at least $\rho$. Then, \cite{KongZhu}*{Proposition 5.2, 5.3} obtained
\begin{equation}\label{eq:deficit-volume}
 \Vol B(p,R)\le C(n,q)\left(\frac t\rho\right)^{q/2}R^{\,n-q},\ \forall p\in M.
\end{equation} 
In fact \cite{KongZhu} only proved \eqref{eq:deficit-volume} for $q=1,2$ but the proof carries over verbatim for all $1\le q<n$.

\begin{proof}[Proof of Proposition~\ref{prop:codim1}]
Let $c_*=c(n,\omega_n/2)$ be the constant of Lemma~\ref{lem:local-width}. Fix $b>\UW_{n-1}(M)$ and let $a=2b/c_*$. If some ball of radius $a$ had volume at least $\frac12\omega_na^n$, Lemma~\ref{lem:local-width} would give $\UW_{n-1}(M)\ge c_*a=2b$, which contradicts our choice of $b$. Hence
\[
 \Vol B(p,a)<\tfrac12\,\omega_na^n,\, \forall p\in M .
\]
 As in \cite{KongZhu}*{Theorem~1.3}, this volume deficit gives a lower bound $\vartheta_n(a^2/2,x)\ge\delta_n$ for all $x\in M$, where $\delta_n>0$ depends only on $n$. Then \eqref{eq:deficit-volume} with $q=1$ and $t=a^2/2$ gives $\Vol B(p,R)\le C_n\,aR^{n-1}=(2C_n/c_*)\,bR^{n-1}$ for all $p\in M$ and $R>0$. Letting $b\downarrow \UW_{n-1}(M)$ proves the first assertion. The second follows by letting $R=\diam M$, since in this case $B(p,R)=M$.
\end{proof}

\subsection{Maps to trees and neighborhoods of geodesics}
A \emph{graph} is a connected polyhedron of dimension (at most) one, and a \emph{tree} is a simply connected graph. In a tree any two points are joined by a unique simple path, and every path between two points contains this path. Three points $x_1,x_2,x_3$ of a tree have a \emph{median}, which is the unique point common to the three simple paths joining them in pairs.

We use the excess estimate of Abresch--Gromoll \cite{AbreschGromoll}*{Section~2} in the following form. Let $(M^n,g)$ be complete with $\Ric_g\ge0$, let $\sigma$ be a minimizing geodesic from $x_-$ to $x_+$. For any $z\in M$ put
\[
 e(z)=\dist(x_-,z)+\dist(x_+,z)-\dist(x_-,x_+),\quad s=\min\{\dist(x_-,z),\dist(x_+,z)\}.
\]
If $\dist(z,\sigma)\le s/2$, then
\begin{equation}\label{eq:excess}
 e(z)\le8\left({\dist(z,\sigma)^n}/{s}\right)^{1/(n-1)} .
\end{equation}

\begin{lemma}\label{lem:tube}
Let $(M^n,g)$ be a complete Riemannian $n$-manifold with $\Ric_g\ge0$, and let $F:M\to T$ be a continuous map to a tree with fibers of diameter at most $\delta>0$. Let $A\subset M$ be compact, let $x_-,x_+\in A$ be points with $\dist(x_-,x_+)=\diam A$, and let $\sigma$ be a minimizing geodesic from $x_-$ to $x_+$. Then
\[
 A\subset\{x\in M:\dist(x,\sigma)<10^n\delta\}.
\]
\end{lemma}

\begin{proof}
Let $x\in A$, and choose minimizing geodesics $\sigma_-$ from $x_-$ to $x$ and $\sigma_+$ from $x_+$ to $x$. Let $y\in T$ be the median of $F(x_-)$, $F(x_+)$ and $F(x)$. Each of the paths $F\circ\sigma$, $F\circ\sigma_-$, $F\circ\sigma_+$ must contain the simple path between the corresponding endpoints, hence they all pass through $y$. So there are points
\[
 p_0\in\sigma,\quad p_-\in\sigma_-,\quad p_+\in\sigma_+
\]
in the fiber $F^{-1}(y)$. The distance between any pair of two points is at most $\delta$. Put $\ell_\pm=\dist(x_\pm,p_0)$. Since $p_\pm$ lies on a minimizing geodesic from $x_\pm$ to $x$,
\begin{equation}\label{eq:tube1}
 \dist(x_\pm,x)=\dist(x_\pm,p_\pm)+\dist(p_\pm,x)\ge\ell_\pm+\dist(x,p_0)-2\delta .
\end{equation}
Both left-hand sides are at most $\diam A=\ell_-+\ell_+$. Hence
\begin{equation}\label{eq:median}
 \dist(x,p_0)\le\min\{\ell_-,\ell_+\}+2\delta .
\end{equation}

Suppose that $\dist(x,p_0)\ge10^n\delta$. Let $z$ be the point at distance $4\delta$ from $p_0$ on a minimizing geodesic from $p_0$ to $x$. Then $\dist(z,x)=\dist(x,p_0)-4\delta$, and \eqref{eq:tube1} gives $\dist(x_\pm,z)\ge \dist(x_\pm,x)-\dist(z,x)\ge\ell_\pm+2\delta$. Therefore $e(z)\ge4\delta$. On the other hand, by  \eqref{eq:tube1} and \eqref{eq:median},
\[
 s\ge \min\{\dist(x,x_-),\dist(x,x_+)\}- \dist(x,p_0)+4\delta\ge\min\{\ell_-,\ell_+\}+2\delta\ge\dist(x,p_0)\ge10^n\delta.
\]
We also have $ \dist(z,\sigma)\le \dist(z,p_0)=4\delta\le s/2$, so \eqref{eq:excess} gives
\[
 e(z)\le8\left({(4\delta)^n}{(10^n\delta)^{-1}}\right)^{1/(n-1)} =8\left(0.4\right)^{n/(n-1)}\delta<4\delta ,
\]
a contradiction. Thus $\dist(x,\sigma)\le\dist(x,p_0)<10^n\delta$. 
\end{proof}

The next proposition uses a covering argument to turn the distance estimates in the previous Lemma into volume estimates. It will be applied to both the noncompact and the closed case of Theorem~\ref{thm:linear}.

\begin{proposition}\label{prop:tree-volume}
Let $(M^n,g)$ be a complete Riemannian manifold with $\Ric_g\ge0$, $F:M\to T$ a continuous map to a tree with fibers of diameter at most $\delta>0$. Then every compact set $A\subset M$ satisfies
\[
 \Vol(A)\le C_n\,\UW_{n-1}(M)\,\delta^{n-2}\,(\diam A+\delta).
\]
\end{proposition}

\begin{proof}
Let $D=\diam A$ and $\lambda=10^n\delta$. By Lemma~\ref{lem:tube}, $A$ lies in the $\lambda$-neighborhood of a minimizing geodesic $\sigma$ of length $D$. Choose a $\lambda$-net of at most $D/\lambda+2$ points on $\sigma$. Then the balls of radius $2\lambda$ centered at these points cover $A$. By Proposition~\ref{prop:codim1} each of them has volume at most $C_n\,w_{n-1}(2\lambda)^{n-1}$. Hence
\[
 \Vol(A)\le\left(\frac D\lambda+2\right)C_n\,w_{n-1}(2\lambda)^{n-1}
 \le C_n'\,w_{n-1}\,\delta^{n-2}(D+\delta). \qedhere
\]
\end{proof}

\subsection{Lifting maps from graphs to trees}

By the definition of $\UW_1$, there exists a map from $M$ to a polyhedron of dimension at most one with small fibers. Since $M$ is connected, its image lies in a connected component, which is a graph. To apply Proposition~\ref{prop:tree-volume} we must replace the graph by a tree, which is done by lifting to the universal cover and we will show the lift is indeed possible.

\begin{lemma}\label{lem:cover-lift}
Let $M$ be a connected manifold, let $f:M\to K$ be a continuous map to a graph, and let $\Gamma=f_*(\pi_1(M))\subset\pi_1(K)$. Let $K_\Gamma$ be the connected covering of $K$ with fundamental group $\Gamma$. Then $f$ lifts to a continuous map $\tilde f:M\to K_\Gamma$ whose induced map on fundamental groups is surjective, and every fiber of $\tilde f$ is contained in a fiber of $f$. If $\Gamma$ is trivial, then $K_\Gamma$ is a tree.
\end{lemma}

\begin{proof}
This is the lifting criterion for covering spaces. If $\Gamma$ is trivial, $K_\Gamma$ is the universal covering of $K$, which is a simply connected graph.
\end{proof}

We recall that a complete Riemannian manifold with $\Ric\ge0$ has at most two ends. Indeed, if it has at least two ends then it must contain a line, and by the splitting theorem it is isometric to a product $N\times\R$, which has at most two ends, and having exactly two ends will force $N$ to be compact.

\begin{lemma}\label{lem:circle}
Let $M$ be a complete noncompact Riemannian manifold with $\Ric\ge0$. There is no continuous map $\varphi:M\to \mathbb{S}^1$ which is constant outside a compact set and induces a nontrivial map $\varphi_*:\pi_1(M)\to\pi_1(\mathbb{S}^1)=\Z$. In particular it cannot induce a surjective $\varphi_*$.
\end{lemma}

\begin{proof}
Suppose such $\varphi$ exists. We may assume that $\varphi=1\in \mathbb{S}^1\subset\mathbb C$ outside a compact set $A$. Let
\[
 E=\{(x,t)\in M\times\R:e^{2\pi it}=\varphi(x)\}
\]
be the pull-back of the universal covering of $\mathbb{S}^1$. Since $\varphi_*$ is nontrivial $\varphi_*(\pi_1(M))$ is a nontrivial subgroup of $\Z$, then there exists $d\in \mathbb N^+$ such that $\varphi_*(\pi_1(M))=d\Z$. It follows that $E$ has $d$ connected components, and each component with the pull-back metric is a complete Riemannian manifold with $\Ric\ge0$.

A ray in $M$ eventually stays in one unbounded connected component $U$ of $M\setminus A$, and the boundary $\partial U\subset A$ is compact. Since $\varphi=1$ on $U$, the sets $U_j=U\times\{dj\}$, $j\in\Z$, are disjoint connected open subsets of $E$. They lie in one connected component $E_0$ of $E$, because a loop $\gamma$ in $M$ with $\varphi_*[\gamma]=d$ lifts to a path from $(x,t)$ to $(x,t+d)$. Each $U_j$ contains a lift of a ray and has compact boundary $\partial U_j\subset\partial U\times\{dj\}$. Hence, for every $N$, the sets $U_0,\dots,U_{N-1}$ are unbounded connected components of the complement in $E_0$ of the compact set $\partial U_0\cup\dots\cup\partial U_{N-1}$. Thus $E_0$ has infinitely many ends, which contradicts $\Ric\ge0$.
\end{proof}

\begin{lemma}\label{lem:tree-lift}
Let $M$ be a complete noncompact Riemannian manifold with $\Ric\ge0$, and let $f:M\to K$ be a continuous map to a graph with fibers of diameter at most $\delta<\infty$. Then $f_*(\pi_1(M))$ is trivial. Consequently $f$ lifts to a map from $M$ to a tree with fibers of diameter at most $\delta$.
\end{lemma}

\begin{proof}
Let $\Gamma=f_*(\pi_1(M))$ and let $\tilde f:M\to K_\Gamma$ be the lift of Lemma~\ref{lem:cover-lift}. Suppose that $\Gamma$ is not trivial. Then $K_\Gamma$ is not a tree. Choose an edge of $K_\Gamma$ outside a maximal subtree and a closed simple path $J$ in the interior of this edge. Let $\chi:K_\Gamma\to \mathbb{S}^1$ wrap $J$ once around the circle and map the complement of $J$ to the point $1$. Then $\chi_*$ is surjective on fundamental groups, and so is $\varphi=\chi\circ\tilde f$.

Choose a loop $\gamma$ in $M$ on which $\varphi$ has degree one. Then $\tilde f(\gamma)\supset J$, because every interior point of $J$ is the only preimage under $\chi$ of its image, and $\tilde f(\gamma)$ is compact. Since the fibers of $\tilde f$ have diameter at most $\delta$,
\[
 \tilde f^{-1}(J)\subset\{x\in M:\dist(x,\gamma)\le\delta\}.
\]
 The distance neighborhood of $\gamma$ is compact, so $\varphi=1$ outside a compact set, which contradicts Lemma~\ref{lem:circle}. Thus $\Gamma$ is trivial, and the last assertion follows from Lemma~\ref{lem:cover-lift}.
\end{proof}

Passing to the covering $K_\Gamma$ is necessary because a nontrivial map onto $\Z$ is induced by a map $K_\Gamma\to\mathbb{S}^1$, but not necessarily by a map $K\to\mathbb{S}^1$. Indeed, every homomorphism $\pi_1(K)\to\Z$ vanishes on $\Gamma$ if $\Gamma$ is contained in the commutator subgroup of $\pi_1(K)$. Note that the argument does not require $f$ to be proper, which is not assumed in the definition of Urysohn width, though this is the case in our construction.

\begin{lemma}\label{lem:tree-lift-closed}
Let $M$ be a closed manifold with $H^1(M;\R)=0$, $f:M\to K$ a continuous map to a graph. Then $f_*(\pi_1(M))$ is trivial, and $f$ lifts to a map from $M$ to a tree whose fibers are contained in fibers of $f$.
\end{lemma}

\begin{proof}
The group $\Gamma=f_*(\pi_1(M))$ is the fundamental group of the graph $K_\Gamma$ and is therefore free. If it were not trivial, it would admit a surjection onto $\Z$, and the composition with $f_*:\pi_1(M)\to\Gamma$ would be a nonzero homomorphism $\pi_1(M)\to\R$. This contradicts $H^1(M;\R)=0$. Now apply Lemma~\ref{lem:cover-lift}.
\end{proof}

\subsection{Proofs of Theorems~\ref{thm:linear} and~\ref{thm:dim3}}

\begin{proof}[Proof of Theorem~\ref{thm:linear}]
(i) Let $\delta>w_1$. By definition of $w_1$ there is a continuous map from $M$ to a graph with fibers of diameter at most $\delta$, and by Lemma~\ref{lem:tree-lift} we may assume that the graph is a tree. Let $p\in M$ and $R>0$. If $R\ge\delta$, Proposition~\ref{prop:tree-volume} applied to $A=\overline B(p,R)$ gives
\[
 \Vol B(p,R)\le C_n\,w_{n-1}\,\delta^{n-2}(2R+\delta)
 \le3C_n\,w_{n-1}\,\delta^{n-2}R .
\]
If $R<\delta$, Proposition~\ref{prop:codim1} gives $\Vol B(p,R)\le C_n\,w_{n-1}R^{n-1}\le C_n\,w_{n-1}\,\delta^{n-2}R$. Now let $\delta\downarrow w_1$. Note that $w_{n-1}\le w_1<\infty$.

(ii) Let $\delta>w_1$. By Lemma~\ref{lem:tree-lift-closed} there is a continuous map from $M$ to a tree with fibers of diameter at most $\delta$. Proposition~\ref{prop:tree-volume} with $A=M$ gives $\Vol(M)\le C_n\,w_{n-1}\,\delta^{n-2}(\diam M+\delta)$. Let $\delta\downarrow w_1$ and use $w_1\le\diam M$.
\end{proof}

\begin{remark}\label{rem:flat}
The bound in Theorem~\ref{thm:linear} has the correct order on the following family of flat manifolds. Let $M=\mathbb{T}^{n-1}\times\R$, where $\mathbb{T}^{n-1}$ is the product of $n-2$ circles of length $a$ and one circle of length $b\le a$. The projections to $\R$ (resp. the product of $\R$ with the first $\mathbb{T}^{n-2}$) gives $w_1\le Ca$  (resp. $w_{n-1}\le b$), and Lemma~\ref{lem:cube} gives $w_1\ge a/2$ and $w_{n-1}\ge b/2$. On the other hand $R^{-1}\Vol B(p,R)\to2a^{n-2}b$ as $R\to\infty$.
\end{remark}

\begin{proof}[Proof of Theorem~\ref{thm:dim3}]
Part (i) is Theorem~\ref{thm:linear}(i) for $n=3$. For part (ii), if $H^1(M;\R)=0$ the claim is Theorem~\ref{thm:linear}(ii) for $n=3$. Otherwise $\pi_1(M)$ is infinite, then the universal covering of $M$ splits isometrically as $N^2\times\R$, where $N$ has nonnegative sectional curvature. Hence $M$ also has nonnegative sectional curvature, and the claim reduces to the result of Perelman, Theorem~\ref{thm:perelman}.
\end{proof}

\subsection{Proof of Theorem~\ref{thm:nc}}\label{sec:noncollapsed}

By \ref{W3} and scaling, we may assume $W=1$, that is,
\begin{equation}\label{eq:nc-normalized}
 \UW_k(M)\le1\quad\text{and}\quad
 \Vol B(x,1)\ge v\quad\text{for all }x\in M .
\end{equation}

\emph{Step 1: a uniform lower bound for $\vartheta_{k+1}$.} We claim that there is $\delta=\delta(n,k,v)>0$ such that every complete $n$-manifold with $\Ric\ge0$ satisfying \eqref{eq:nc-normalized} has
\begin{equation}\label{eq:gap}
 \vartheta_{k+1}(1,x)\ge\delta\quad\text{for all }x\in M .
\end{equation}
If not, there are manifolds $(M_i,g_i)$ satisfying \eqref{eq:nc-normalized} and points $x_i\in M_i$ with $\vartheta_{k+1}(1,x_i)\to0$. By (KZ1) a subsequence of $(M_i,g_i,x_i)$ converges to a product $\R^{k+1}\times Y$. Since $\Vol B(x_i,1)\ge v$, Lemma~\ref{lem:split-cube} applies with $j=k+1$ and gives $\UW_k(M_i)\to\infty$. This contradicts $\UW_k(M_i)\le1$.

\emph{Step 2: the volume bound.} \eqref{eq:gap} implies
\[
 (k+1)\lambda_{k+1}(1,x)\ge\vartheta_{k+1}(1,x)\ge\delta .
\]
Thus the $n-k$ eigenvalues $\lambda_{k+1},\dots,\lambda_n$ of $D_1$ are at least $\rho=\delta/(k+1)$ at every point, and taking $t=1$ in \eqref{eq:deficit-volume} gives $\Vol B(p,R)\le C(n,k,v)R^k$ for all $p$ and $R$. \qed

\appendix

\section{Smoothing \texorpdfstring{$C^1$}{C1} warping functions}\label{sec:warped}

The examples in this paper are built from doubly warped products whose warping functions are piecewise smooth and $C^1$. We need a smoothing procedure to produce a globally smooth function. It is a reminiscence of Perelman's gluing lemma \cite{Perelman97}*{Section~4}. There, it is shown that two manifolds with positive Ricci curvature can be glued along isometric boundaries if the sum of their second fundamental forms is positive definite. A slight difference is that in our case the second fundamental forms of the two sides agree, but the doubly warped product structure helps. Eventually, the smoothing reduces to the following elementary lemma. It shows that the warping functions can be smoothed without losing strict inequalities that are linear in the second derivatives. %It applies to lower bounds for the Ricci curvatures of doubly warped products, such as \eqref{eq:sph-ricci}, and to conditions such as $a'<0$, $b'>0$ or $b''<0$.

\begin{lemma}[Smoothing]\label{lem:smoothing}
Let $I$ be an open interval, let $t_0\in I$, and let $a,b:I\to(0,\infty)$ be functions of class $C^1$ whose restrictions to $I\cap(-\infty,t_0]$ and to $I\cap[t_0,\infty)$ are smooth. Let $\Phi_1,\dots,\Phi_N$ be expressions of the form
\[
 \Phi_\nu[a,b]=A_\nu\,a''+B_\nu\,b''+C_\nu ,
\]
where $A_\nu$, $B_\nu$, $C_\nu$ are continuous functions of $(a,b,a',b')\in(0,\infty)^2\times\R^2$. Suppose that $\Phi_\nu[a,b]>0$ on $I\setminus\{t_0\}$ and that both one-sided limits of $\Phi_\nu[a,b]$ at $t_0$ are positive. Then for every $\delta>0$ there are smooth functions $\tilde a,\tilde b:I\to(0,\infty)$ such that
\begin{enumerate}[label=\textup{(\roman*)}]
\item $\tilde a=a$ and $\tilde b=b$ outside $(t_0-\delta,t_0+\delta)$;
\item $|\tilde a-a|+|\tilde a'-a'|+|\tilde b-b|+|\tilde b'-b'|<\delta$ on $I$;
\item $\Phi_\nu[\tilde a,\tilde b]>0$ on $I$ for every $\nu$.
\end{enumerate}
If one of the two functions is smooth on $I$, it can be left unchanged.
\end{lemma}

\begin{proof}
We may assume that $J=[t_0-\delta,t_0+\delta]\subset I$. On each of the two halves of $J$ the functions $\Phi_\nu[a,b]$ are continuous up to $t_0$ and positive, so $\Phi_\nu[a,b]\ge2c_0>0$ on $J\setminus\{t_0\}$. The second derivatives $a''$, $b''$ are bounded on $J\setminus\{t_0\}$, and since $a$ and $b$ are of class $C^1$ these bounded functions are their second derivatives in the sense of distributions.

Let $\varphi_\rho$ be a nonnegative mollifier supported in $(-\rho,\rho)$, and put $a_\rho=a*\varphi_\rho$ and $b_\rho=b*\varphi_\rho$. As $\rho\to0$, the functions $a_\rho,a_\rho',b_\rho,b_\rho'$ converge to $a,a',b,b'$ uniformly on $[t_0-\delta/2,t_0+\delta/2]$, and $a_\rho''=a''*\varphi_\rho$, $b_\rho''=b''*\varphi_\rho$. Write $Z=(a,b,a',b')$ and $Z_\rho=(a_\rho,b_\rho,a_\rho',b_\rho')$. Then
\[
 \Phi_\nu[a_\rho,b_\rho](t)
 =\int\varphi_\rho(t-\tau)\left\{A_\nu(Z_\rho(t))\,a''(\tau)+B_\nu(Z_\rho(t))\,b''(\tau)+C_\nu(Z_\rho(t))\right\}\,d\tau .
\]
Since $Z$ is uniformly continuous on $J$ and $Z_\rho\to Z$ uniformly, $|Z_\rho(t)-Z(\tau)|\to0$ uniformly for $|t-\tau|<\rho$. Because $A_\nu,B_\nu,C_\nu$ are continuous and $a'',b''$ are bounded, the integrand differs from $\Phi_\nu[a,b](\tau)$ by a quantity that tends to zero uniformly. Hence, for small $\rho$,
\[
 \Phi_\nu[a_\rho,b_\rho]\ge c_0,
\]
on $[t_0-\delta/2,t_0+\delta/2]$.

Let $\chi$ be a smooth function with values in $[0,1]$ which equals $1$ on $[t_0-\delta/4,t_0+\delta/4]$ and has support in $(t_0-\delta/2,t_0+\delta/2)$, and put
\[
 \tilde a=\chi a_\rho+(1-\chi)a,\quad
 \tilde b=\chi b_\rho+(1-\chi)b .
\]
These functions are smooth and satisfy (i). On the set where $\chi=1$ they coincide with $a_\rho,b_\rho$. On the set $\delta/4\le|t-t_0|\le\delta/2$ the functions $a$ and $b$ are smooth, so $a_\rho\to a$ and $b_\rho\to b$ in $C^2$ there. Consequently $\tilde a\to a$ and $\tilde b\to b$ in $C^2$ on this set, and $\Phi_\nu[\tilde a,\tilde b]\to\Phi_\nu[a,b]\ge2c_0$ uniformly. This proves (iii) for small $\rho$, and (ii) follows from the uniform convergence of $Z_\rho$. If $a$ is smooth, the same argument applies with $\tilde a=a$, since then $a''$ is continuous.
\end{proof}

\bibliographystyle{alpha}
\bibliography{ricci_width_volume}

\end{document}